\documentclass[reqno]{amsart}
\usepackage[T1]{fontenc}
\usepackage[utf8]{inputenc}

\usepackage[colorlinks=true, linkcolor=blue]{hyperref}
\usepackage{amsmath}
\usepackage{amssymb}
\usepackage{amsthm}
\usepackage{indentfirst}
\usepackage{commath}
\usepackage{tikz-cd}

\usepackage{csquotes}

\usepackage{enumitem}
\usepackage[english]{babel}
\usepackage[new]{old-arrows}

\usepackage{dsfont}

\usepackage[
    backend=biber,
    style=numeric,
    sorting=nyt,
maxbibnames=99
]{biblatex}

\title{Unstable operations on algebraic \texorpdfstring{$K$}{K}-theory of derived schemes}

\theoremstyle{definition}
\newtheorem{definition}{Definition}[section]

\theoremstyle{definition}
\newtheorem{remark}[definition]{Remark}

\theoremstyle{plain}
\newtheorem{theorem}[definition]{Theorem}

\theoremstyle{plain}
\newtheorem*{thmA}{Theorem A}
\newtheorem*{thmB}{Theorem B}
\newtheorem*{thmC}{Theorem C}
\newtheorem*{corD}{Corollary D}

\theoremstyle{plain}
\newtheorem{prop}[definition]{Proposition}
\theoremstyle{plain}
\newtheorem{corollary}[definition]{Corollary}
\theoremstyle{plain}
\newtheorem{lemma}[definition]{Lemma}
\theoremstyle{definition}
\newtheorem{example}[definition]{Example}
\theoremstyle{definition}
\newtheorem{construction}[definition]{Construction}

\begin{document}
\author{Hung-Chun Yu}
\address{Department of Mathematics, Florida State University, Tallahassee, FL 32306, USA}
\email{hy23b@fsu.edu}
\date{December 29, 2026}
\sloppy

\begin{abstract}
We extend algebraic $K$-theory spaces and their associated operations from smooth affine schemes to quasi-compact and quasi-separated (qcqs) derived schemes. In particular, we construct $\lambda$-operations on the algebraic $K$-theory spaces of qcqs derived schemes and use them to define the corresponding $\gamma$-operations and Adams operations. We then compare our construction of Adams operations with that given by Annala--Hoyois--Iwasa.
\end{abstract}
\maketitle
\setcounter{tocdepth}{1}
\tableofcontents

\section*{Introduction}\label{sec0}
The group $K_0$ of a ring or a scheme can be constructed from finitely generated projective modules or perfect complexes, respectively. To understand algebraic structures on $K_0$, it is therefore natural to study those arising from such modules or perfect complexes. An important algebraic structure on $K_0$ is $\lambda$-operations, which are induced from the exterior powers $\bigwedge^k$. These operations give rise to $\gamma$-operations and hence to the $\gamma$-filtration and its associated graded ring. The latter was used to formulate the Grothendieck--Riemann--Roch theorem in \autocite[Exp.~VIII, Theorem 3.6]{berthelot1971seminaire}. After the development of higher algebraic $K$-theory, it is natural to ask whether operations defined on $K_0$ can be lifted to the higher algebraic $K$-theory $K_n$ or the algebraic $K$-theory space. Various constructions lift $\lambda$-operations, $\gamma$-operations or Adams operations from $K_0$ to higher algebraic $K$-theory, see \autocite{kratzer1980lambda,hiller1981lambda,soule1985operations,grayson1989exterior,grayson1992adams,levine1997lambda,lecomte1999simplicial}.

For a regular Noetherian separated scheme $S$, Riou showed that every operation $K_0^n\longrightarrow K_0$ on $\mathrm{Sm}^{\mathrm{sep,ft}}/S$ lifts uniquely to an operation $K^n\longrightarrow K$ in the $\mathbb{A}^1$-homotopy category \autocite[Theorem~1.1.4]{riou2010algebraic}. In particular, the $\lambda$-ring structure on $K_0$ lifts uniquely to one on $K$ \autocite[Theorem~2.3.1]{riou2010algebraic}. Cisinski and Zanchetta extended the lifting of operations to possibly non-regular schemes of finite type over a field of characteristic zero \autocite[Theorem~2.3]{Cis2012} and over a regular Noetherian base of finite dimension \autocite[Corollary~3.5]{zanchetta2021unstable}, respectively. When the base is also divisorial, Zanchetta deduced a $\lambda$-ring structure on $K$ \autocite[Theorem~7.1]{zanchetta2021unstable}. These $\lambda$-ring structures are obtained abstractly, by lifting the one on $K_0$. We generalize them to all qcqs derived schemes, with $\lambda$-operations induced by derived exterior powers.

\begin{thmA}\phantomsection\label{A}

For every derived stack $\mathfrak{X}$, we construct derived exterior powers $\mathbf{L}\bigwedge^k_\mathfrak{X}$ on $\mathrm{Perf}(\mathfrak{X})$, which induce maps $\lambda^k_\mathfrak{X}\colon K(\mathfrak{X})\longrightarrow K(\mathfrak{X})$, natural in $\mathfrak{X}$, with $\pi_0\lambda^k_\mathfrak{X}[E]=[\mathbf{L}\bigwedge^k_\mathfrak{X}E]$ for $E\in\mathrm{Perf}(\mathfrak{X})$. When restricted to qcqs derived schemes, these make $K$ a $\lambda$-ring in the homotopy category $\mathcal{H}_s(\mathrm{dSch}^{\mathrm{qcqs}})$ of $\mathrm{Shv}(\mathrm{dSch}^{\mathrm{qcqs}})$, in the sense of \hyperref[2.17]{Definition~\ref*{2.17}}. If $X=\mathrm{Spec}(R)$ is a derived affine scheme, then $\pi_0\lambda^k_X$ is the classical $\lambda$-operation on $K_0(R)\cong K_0(\pi_0R)$. (\hyperref[2.10]{Constructions~\ref*{2.10}} and \hyperref[2.15]{\ref*{2.15}}, \hyperref[2.18]{Lemma~\ref*{2.18}}, \hyperref[2.19]{Propositions~\ref*{2.19}} and \hyperref[2.20]{\ref*{2.20}}.)
\end{thmA}

Here we use that $\mathbf{L}\bigwedge^k_\mathfrak{X}$ is a polynomial functor and that polynomial functors induce maps on $K$-theory spaces \autocite[Theorem~1.1]{barwick2022ktheorypolynomialfunctors}. For $X$ divisorial and of finite type over a regular divisorial Noetherian base of finite dimension, the maps $\lambda^k_X$ induce the same operations on $K_r(X)$ as those of Zanchetta \autocite[Theorem~4.1 and Corollary~4.2]{kock2025comparison}.

We also generalize the description of operations in \autocite[Theorem~1.1.4]{riou2010algebraic} (\hyperref[0.1]{Theorem~\ref*{0.1}} below), for $S=\mathrm{Spec}(\mathbb{Z})$, to qcqs derived schemes, with no Noetherian or finite-type hypothesis.

\begin{thmB}\phantomsection\label{B}
For every integer $n\geq 0$, restriction and $\pi_0$ induce a bijection
\[
\mathrm{Hom}_{\mathcal{H}_s(\mathrm{dSch}^{\mathrm{qcqs}})}(K^n,K)\cong\mathrm{Hom}_{\mathrm{PSh}(\mathrm{Sm}^{\mathrm{sep,ft}},\mathrm{Sets})}(K_0^n,K_0).
\]

(\hyperref[1.7]{Corollaries~\ref*{1.7}} and \hyperref[1.9]{\ref*{1.9}}, the proof of \hyperref[2.19]{Proposition~\ref*{2.19}}, and \hyperref[0.1]{Theorem~\ref*{0.1}} below for $S=\mathrm{Spec}(\mathbb{Z})$.)

\end{thmB}

We write $\psi^k$, $k\geq 1$, for the Adams operations associated with the $\lambda$-operations of \hyperref[A]{Theorem~A} (\hyperref[2.21]{Definition~\ref*{2.21}}). Stable Adams operations were constructed by Riou over a regular base, rationally and also after inverting only $k$ \autocite[Definition~5.3.2 and the discussion after it]{riou2010algebraic}, and by Annala, Hoyois, and Iwasa over derived schemes, without $\mathbb{A}^1$-invariance \autocite[Example~9.6]{annala2024atiyahdualitymotivicspectra}. We compare $\psi^k$ with the stable Adams operation of Annala, Hoyois, and Iwasa.

\begin{thmC}\phantomsection\label{C}
For every integer $k\geq 1$, after inverting $k$, the Adams operation $\psi^k$ of \hyperref[2.21]{Definition~\ref*{2.21}} agrees with the operation induced on $K[1/k]$ by the stable Adams operation $\tilde{\psi}^k$ on $\mathrm{KGL}[1/k]$ of \autocite[Example~9.6]{annala2024atiyahdualitymotivicspectra}. (\hyperref[3.10]{Proposition~\ref*{3.10}}.)
\end{thmC}

Riou decomposed $\mathrm{KGL}_{\mathbb{Q}}$ into eigenspaces of the stable Adams operations over a regular base \autocite[Theorem~5.3.10 and Corollary~5.3.15]{riou2010algebraic}, and Annala, Hoyois, and Iwasa did this over derived schemes \autocite[Proposition~9.13]{annala2024atiyahdualitymotivicspectra}. Together with \hyperref[C]{Theorem~C}, the latter gives the following decomposition of $K$-theory spaces.

\begin{corD}\phantomsection\label{D}
Let $X$ be a qcqs derived scheme, let $\mathrm{KGL}\in\mathrm{MS}_X$ be the motivic spectrum representing algebraic $K$-theory, and let $\mathrm{KGL}_{\mathbb{Q}}\simeq\bigoplus_{i\in\mathbb{Z}}\mathrm{KGL}^{(i)}_{\mathbb{Q}}$ be its Adams decomposition \autocite[Proposition~9.13]{annala2024atiyahdualitymotivicspectra}. Then there is a decomposition of grouplike $\mathbb{E}_\infty$-spaces
\[
K(X)_{\mathbb{Q}}\simeq\bigoplus_{i\in\mathbb{Z}}K^{(i)}(X)_{\mathbb{Q}},\qquad K^{(i)}(X)_{\mathbb{Q}}:=\mathrm{Map}_{\mathrm{MS}_X}(\mathbf{1}_X,\mathrm{KGL}^{(i)}_{\mathbb{Q}}),
\]
such that for every $n\geq 0$ and $k\geq 2$, $\pi_nK^{(i)}(X)_{\mathbb{Q}}$ is the $k^i$-eigenspace of $\pi_n\psi^k_X\otimes\mathbb{Q}$ on $K_n(X)\otimes\mathbb{Q}$. (\hyperref[3.12]{Corollary~\ref*{3.12}}.)
\end{corD}

\subsection*{Relation to prior work}

 $\mathbb{A}^1$-homotopy theory, introduced by Morel and Voevodsky,
provides a flexible framework for studying such operations.  Over a regular base scheme, algebraic $K$-theory of smooth schemes is represented in the $\mathbb{A}^1$-homotopy category by $\mathbb{Z}\times\mathrm{Gr}$, where $\mathrm{Gr}$ is the infinite Grassmannian \autocite[Section~4, Theorem~3.13]{morel19991}. Based on this result, Riou provided a strong description of operations on algebraic $K$-theory under the framework of $\mathbb{A}^1$-homotopy theory:

\begin{theorem}[Riou, {\autocite[Theorem 1.1.4]{riou2010algebraic}}]\label{0.1}
Let $S$ be a regular Noetherian separated scheme. For every integer $n\geq 0$, we have a bijection induced by $\pi_0$
\begin{align*}
\mathrm{Hom}_{\mathcal{H}(\mathrm{Sm}^{\mathrm{sep,ft}}/S)}(K^n,K)\simeq \mathrm{Hom}_{\mathrm{PSh}(\mathrm{Sm}^{\mathrm{sep,ft}}/S,\mathrm{Sets})}(K_0^n,K_0),
\end{align*}
where $\mathrm{Sm}^{\mathrm{sep,ft}}/S$ denotes the category of smooth separated schemes of finite type over $S$, $\mathcal{H}(\mathrm{Sm}^{\mathrm{sep,ft}}/S)$ is the $\mathbb{A}^1$-homotopy category of simplicial sheaves on $\mathrm{Sm}^{\mathrm{sep,ft}}/S$, and $\mathrm{PSh}(\mathrm{Sm}^{\mathrm{sep,ft}}/S,\mathrm{Sets})$ is the category of presheaves of sets on $\mathrm{Sm}^{\mathrm{sep,ft}}/S$.
\end{theorem}
This result says that operations on algebraic $K$-theory spaces on $\mathrm{Sm}^{\mathrm{sep,ft}}/S$ are uniquely (up to $\mathbb{A}^1$-weak equivalence) determined by their behavior on $K_0$. Moreover, this can be extended to certain non-regular schemes, as shown in Cisinski’s unpublished notes \autocite{Cis2012} and in Zanchetta's work \autocite{zanchetta2021unstable}:

\begin{theorem}[Cisinski, {\autocite[Theorem 2.3]{Cis2012}}]\label{0.2}
    Let $k$ be a field of characteristic zero. For any integer $n\geq 0$, we have a bijection induced by the restriction and $\pi_0$
\begin{align*}
    \mathrm{Hom}_{\mathcal{H}_{s}(\mathrm{Sch}^{\mathrm{ft}}/k)}(K^n,K)&\simeq \mathrm{Hom}_{\mathrm{PSh}(\mathrm{Sm}^{\mathrm{sep,ft}}/k,\mathrm{Sets})}(K_0^n,K_0).
\end{align*}
\end{theorem}

\begin{theorem}[Zanchetta, {\autocite[Corollary 3.5]{zanchetta2021unstable}}]\label{0.3}
Let $S$ be a regular Noetherian scheme of finite dimension, which is divisorial or separated when it is the base scheme of divisorial or separated schemes, respectively. For any integer $n\geq 0$, all the maps in the following commutative diagram are bijective:
\[
\begin{tikzcd}[column sep=small]
{\mathrm{Hom}_{\mathcal{H}_s(\mathrm{DSch}^{\mathrm{ft}}/S)}(K^n,K)} \arrow[d] & {\mathrm{Hom}_{\mathcal{H}_s(\mathrm{Sch}^{\mathrm{ft}}/S)}(K^n,K)} \arrow[d] \arrow[l] \arrow[r] & {\mathrm{Hom}_{\mathcal{H}_s(\mathrm{Sch}^{\mathrm{sep},\mathrm{ft}}/S)}(K^n,K)} \arrow[d] \\
{\mathrm{Hom}_{\mathcal{H}(\mathrm{DSm}^{\mathrm{ft}}/S)}(K^n,K)}               & {\mathrm{Hom}_{\mathcal{H}(\mathrm{Sm}^{\mathrm{ft}}/S)}(K^n,K)} \arrow[l] \arrow[r]               & {\mathrm{Hom}_{\mathcal{H}(\mathrm{Sm}^{\mathrm{sep},\mathrm{ft}}/S)}(K^n,K)}            
\end{tikzcd}
\]
where the vertical maps are induced from the restriction functors followed by $\mathbb{A}^1$-homotopy localization functors, and the horizontal maps are induced from the restriction functors. Here $\mathrm{DSch}^{\mathrm{ft}}/S$ and $\mathrm{DSm}^{\mathrm{ft}}/S$ denote the full subcategories of divisorial schemes in $\mathrm{Sch}^{\mathrm{ft}}/S$ and $\mathrm{Sm}^{\mathrm{ft}}/S$, respectively.
\end{theorem}

\hyperref[B]{Theorem~B} is the corresponding statement for qcqs derived schemes. Since $K$ is not $\mathbb{A}^1$-invariant on $\mathrm{dSch}^{\mathrm{qcqs}}$, the proof of \hyperref[0.1]{Theorem~\ref*{0.1}} does not apply directly. Instead, we show that $K$ on $\mathrm{dSch}^{\mathrm{qcqs}}$ is obtained from its restriction to a smaller subcategory through certain extension functors. Hence operations on $K$ are determined by their restrictions to this subcategory (\hyperref[1.4]{Corollaries~\ref*{1.4}}, \hyperref[1.7]{\ref*{1.7}}, and \hyperref[1.9]{\ref*{1.9}}).

\subsection*{Organization of the paper}
In \hyperref[sec1]{Section~\ref*{sec1}}, we extend algebraic $K$-theory from smooth affine schemes to qcqs derived schemes through certain functors, and show that any operation with $n$ operands defined on the algebraic $K$-theory for smooth affine schemes admits a unique (up to weak equivalence of spaces) extension to that on algebraic $K$-theory for qcqs derived schemes.

In \hyperref[sec2]{Section~\ref*{sec2}}, we construct derived exterior powers on $\mathrm{Perf}(\mathfrak{X})$ (\hyperref[2.10]{Construction~\ref*{2.10}}) for $\mathfrak{X}$ a derived stack and show that they are polynomial functors introduced in \autocite[]{barwick2022ktheorypolynomialfunctors}. These derived exterior powers further induce operations on algebraic $K$-theory spaces. We will show that, on qcqs derived schemes, these operations form $\lambda$-operations and give algebraic $K$-theory spaces a $\lambda$-ring structure whose corresponding induced structure on $K_0$ restricted to smooth affine schemes is the usual $\lambda$-operations given by the classical exterior powers. After we obtain $\lambda$-operations, we then define $\gamma$-operations and Adams operations.

In \hyperref[sec3]{Section~\ref*{sec3}}, we discuss stable Adams operations. Using the non-$\mathbb{A}^1$-invariant motivic spectra of Annala, Hoyois, and Iwasa, we show that after inverting $k$ our $\psi^k$ agrees with the operation induced by the stable Adams operation on $\mathrm{KGL}[1/k]$ of \autocite[Example 9.6]{annala2024atiyahdualitymotivicspectra}, and deduce the rational Adams decomposition of $K_n(X)$ for qcqs derived schemes $X$.

\subsection*{Notation and conventions}
We use basic notions of derived algebraic geometry, for which we refer the reader to the survey of To{\"e}n \autocite{toen2014derived} and the lecture notes of Khan \autocite{khan2025introduction}.

Let $i\colon \mathcal{C}\longhookrightarrow \mathcal{D}$ be an inclusion functor between $\infty$-categories. We denote restriction along \(i\) by \(i^*\). Its left adjoint, the left Kan extension along \(i\), is denoted by \(i_!\) or \(\mathrm{LKE}_i\), while its right adjoint, the right Kan extension along \(i\), is denoted by \(i_*\) or \(\mathrm{RKE}_i\). When no confusion can arise, we omit the subscript and simply write \(\mathrm{LKE}\) and \(\mathrm{RKE}\).

We write $K$ for algebraic $K$-theory spaces defined on small stable $\infty$-categories via Waldhausen $S$-construction, and for a derived stack $\mathfrak{X}$, $K(\mathfrak{X})$ is defined to be $K(\mathrm{Perf}(\mathfrak{X}))$, where $\mathrm{Perf}(\mathfrak{X})$ is the stable $\infty$-category of perfect complexes on $\mathfrak{X}$.

When we talk about sheaves on a site $\mathcal{C}$, unless otherwise specified, we mean $(\infty,1)$-sheaves valued in the $\infty$-category of spaces $\mathrm{Spc}$, and we denote the $\infty$-category of $(\infty,1)$-sheaves on $\mathcal{C}$ with value $\mathrm{Spc}$ (resp.\ $\mathcal{D}$) by $\mathrm{Shv}(\mathcal{C})$ (resp.\ $\mathrm{Shv}(\mathcal{C},\mathcal{D})$). For presheaves, we write $\mathrm{PSh}(\mathcal{C})$ (resp.\ $\mathrm{PSh}(\mathcal{C},\mathcal{D})$) for the $\infty$-category of presheaves on $\mathcal{C}$ with value $\mathrm{Spc}$ (resp.\ $\mathcal{D}$). Throughout this paper, we mainly focus on certain full subcategories $\mathcal{C}^*/S$ of the category $\mathrm{dSch}/S$ of derived schemes over a base derived scheme $S$. Here $\mathcal{C}/S\in\{\mathrm{dSch}/S,\mathrm{dAff}/S,\mathrm{dSm}/S,\mathrm{SmAff}/S,\mathrm{Sm}/S\}$ is the category of derived schemes over $S$, derived affine schemes (over $\mathbb{Z}$), qcqs derived schemes smooth over $S$, affine schemes (over $\mathbb{Z}$) smooth over $S$, and qcqs schemes smooth over $S$, respectively, with $*\in \{\mathrm{qcqs},\mathrm{qc},\mathrm{sep},\mathrm{aff}\text{-}\Delta,\mathrm{ft}\}$ the property of quasi-compact and quasi-separated, quasi-compact, separated over $S$, affine absolute diagonal, and finite type over $S$, respectively. We will omit the base $S$ when $S=\mathrm{Spec}(\mathbb{Z})$. In these cases, the topology on $\mathcal{C}^*/S$ is the Nisnevich topology. We denote the homotopy category of the $\infty$-category $\mathrm{Shv}(\mathcal{C}^*/S)$ by $\mathcal{H}_s(\mathcal{C}^*/S)$, and its $\mathbb{A}^1$-homotopy category by $\mathcal{H}(\mathcal{C}^*/S)$.

For a sheaf or a space $F$ with an addition, such as $K$ or $K(X)$, we write $F[1/k]$ and $F_{\mathbb{Q}}$ for the colimits of $F\xrightarrow{\cdot k}F\xrightarrow{\cdot k}\cdots$ and $F\xrightarrow{\cdot 2}F\xrightarrow{\cdot 3}\cdots$, so that $\pi_n(F[1/k])=\pi_nF[1/k]$ and $\pi_n(F_{\mathbb{Q}})=\pi_nF\otimes\mathbb{Q}$ for $n\geq 0$.

\subsection*{Acknowledgments}
I would like to thank Adeel Khan for his generous help, many valuable discussions, and suggestions on this paper. I also thank Ettore Aldrovandi for taking the time to listen to me talk about this work and for helpful conversations. The main part of this paper was completed during my visit to the National Center for Theoretical Sciences (NCTS) in Taiwan, and I thank the center for its hospitality and for supporting my living expenses during the visit.

\section{Extension from smooth affine schemes}\label{sec1}
 It is known that algebraic $K$-theory satisfies both Zariski and Nisnevich descent on qcqs derived schemes; see \autocite[Theorems 10.3 and 10.8]{thomason2013higher} for finite-dimensional Noetherian schemes, or \autocite[Theorem 2.13]{khan2022k} for qcqs derived schemes. In this section, we regard algebraic $K$-theory as a sheaf on certain subcategories of $\mathrm{dSch}^{\mathrm{qcqs}}$ and construct extension functors on sheaves that extend algebraic $K$-theory from $\mathrm{SmAff}/S$ to $\mathrm{dSch}^{\mathrm{qcqs}}/S$. We begin with a general fact describing how a restriction functor, together with its left and right adjoints, interacts with sheaves.

\begin{lemma}\label{1.1}
Let $i\colon \mathcal{C}\longhookrightarrow \mathcal{D}$ be an inclusion functor between sites, and let $i^{*}\colon \mathrm{PSh}(\mathcal{D})\longrightarrow \mathrm{PSh}(\mathcal{C})$ be the restriction functor along $i$. Then
    \begin{enumerate}
        \item The functor $i^*$ preserves sheaves if $i$ is continuous, and $i_*$ preserves sheaves if $i$ is cocontinuous.
        \item Assume $i$ is continuous and cocontinuous, and restrict the domains and the codomains of $i^{*}$ and $i_{*}$ to the categories of sheaves. Then $i_{*}\colon \mathrm{Shv}(\mathcal{C})\longrightarrow \mathrm{Shv}(\mathcal{D})$ is right adjoint to $i^{*}$, and $Li_{!}\colon \mathrm{Shv}(\mathcal{C})\longrightarrow \mathrm{Shv}(\mathcal{D})$ is left adjoint to $i^*$ provided the localization functor $L\colon \mathrm{PSh}(\mathcal{D})\longrightarrow \mathrm{Shv}(\mathcal{D})$ exists.
    \end{enumerate}
\end{lemma}

 In general, $i_!$ does not preserve sheaves, but the following lemma implies it maps $K|_{\mathrm{SmAff}/R}$ to $K|_{\mathrm{dAff}/R}$, which are both sheaves.

\begin{lemma}[{\autocite[Lemma A.0.5]{elmanto2020modules}}]\label{1.2}
    Let $R$ be a derived commutative ring and $X\colon \mathrm{dCAlg}/R\longrightarrow \mathrm{Spc}$ a functor from the category of derived commutative algebras over $R$ to the category of spaces, which is left Kan extended from $\mathrm{SmCAlg}/R$, the category of smooth commutative algebras over $R$. For any monoid structure on $X$, the group completion $X^{\mathrm{gp}}\colon \mathrm{dCAlg}/R\longrightarrow \mathrm{Spc}$ is also left Kan extended from $\mathrm{SmCAlg}/R$.
\end{lemma}

\begin{remark}[{\autocite[Example A.0.6(1)]{elmanto2020modules}}]\label{1.3}
    In particular, the algebraic $K$-theory $K|_{\mathrm{dAff}/R}$ on derived affine schemes over $R$, which is the group completion of the stack of locally free sheaves of finite type, is left Kan extended from $\mathrm{SmAff}/R$.
\end{remark}
 With this remark, we can lift operations with $n$ operands defined on $K|_{\mathrm{SmAff}/R}$ to operations on $K|_{\mathrm{dAff}/R}$.

\begin{corollary}\label{1.4}
    Given a derived commutative ring $R$, for any integer $n\geq 0$, we have an equivalence between mapping spaces induced from the restriction functor
    \[
        \mathrm{Map}(K^n|_{\mathrm{dAff}/R},\mathcal{F})\simeq \mathrm{Map}(K^n|_{\mathrm{SmAff}/R}, \mathcal{F}|_{\mathrm{SmAff}/R}),
    \]
where $\mathcal{F}$ is any sheaf on $\mathrm{dAff}/R$.
\end{corollary}
\begin{proof}
 By \autocite[Remark 5.5.8.16(2)]{lurie2009higher}, every object of $\mathcal{P}_{\Sigma}(\mathrm{SmAff}/R)$ is a sifted colimit of representable presheaves, where \(\mathcal{P}_{\Sigma}(\mathrm{SmAff}/R)\) denotes the category of presheaves of spaces on \(\mathrm{SmAff}/R\) that preserve finite products. In particular, sheaves on $\mathrm{SmAff}/R$ are sifted colimits of representable presheaves. From this, we deduce that $\mathrm{LKE}$ commutes with finite products. Then from  \hyperref[1.3]{Remark~\ref*{1.3}} and the adjunction, we have
    \begin{align*}
        \mathrm{Map}(K^n|_{\mathrm{dAff}/R},\mathcal{F})&\simeq \mathrm{Map}(\mathrm{LKE}(K|_{\mathrm{SmAff}/R})^n, \mathcal{F})\\
        &\simeq \mathrm{Map}(\mathrm{LKE}(K^n|_{\mathrm{SmAff}/R}), \mathcal{F})\\
        &\simeq \mathrm{Map}(K^n|_{\mathrm{SmAff}/R}, i^*(\mathcal{F}))\\
        &\simeq \mathrm{Map}(K^n|_{\mathrm{SmAff}/R}, \mathcal{F}|_{\mathrm{SmAff}/R}),
    \end{align*}
    where $i\colon \mathrm{SmAff}/R\longhookrightarrow \mathrm{dAff}/R$ is the inclusion functor.
\end{proof}
 Before proceeding to other extension functors, we first require the following comparison theorem, which provides a sufficient criterion for determining whether a subsite is dense in a site.

\begin{lemma} [{\autocite[Lemma C.3]{hoyois2015quadratic}}]\label{1.5}
Let $\mathcal{D}$ be an $\infty$-category, and $u\colon \mathcal{C}\longrightarrow\mathcal{D}$ a fully faithful functor. Let $\tau$ and $\rho$ be quasi-topologies on $\mathcal{C}$ and $\mathcal{D}$, respectively; let $\bar{\tau}$ and $\bar{\rho}$ be the coarsest topologies containing $\tau$ and $\rho$, respectively. Suppose that
\begin{enumerate}
    \item Every $\tau$-sieve is generated by a cover $\{U_i\longrightarrow X\}$ such that:
    \begin{enumerate}
        \item the fiber products $U_{i_0}\times_X\cdots \times_X U_{i_n}$ exist and are preserved by $u$;
        \item $\{u(U_i)\longrightarrow u(X)\}$ is a $\bar{\rho}$-cover in $\mathcal{D}$.
    \end{enumerate}
    \item For every $X\in \mathcal{C}$ and every $\rho$-sieve $R\hookrightarrow u(X)$, $u^*(R)\hookrightarrow X$ is a $\bar{\tau}$-sieve in $\mathcal{C}$.
    \item Every $X\in\mathcal{D}$ admits a $\bar{\rho}$-cover $\{U_i\longrightarrow X\}$ such that the fiber products $U_{i_0}\times_X\cdots \times_X U_{i_n}$ exist and belong to the essential image of $u$.
\end{enumerate}
Then the adjunction $u^*\dashv u_*$ restricts to an equivalence of $\infty$-categories $\mathrm{Shv}_{\rho}(\mathcal{D})\simeq \mathrm{Shv}_{\tau}(\mathcal{C})$.
    
\end{lemma}

\begin{theorem}\label{1.6}
    Given a derived scheme $S$, we have equivalences between sheaves $K|_{\mathrm{Sm}/S}\simeq \mathrm{RKE}(K|_{\mathrm{SmAff}/S})$ in $\mathrm{Shv}(\mathrm{Sm}/S)$ and $ K|_{\mathrm{dSch}^{\mathrm{qcqs}}/S}\simeq \mathrm{RKE}(K|_{\mathrm{dAff}/S})$ in $\mathrm{Shv}(\mathrm{dSch}^{\mathrm{qcqs}}/S)$, where the functors $\mathrm{RKE}$ are the right Kan extensions along the corresponding inclusion functors.
\end{theorem}

\begin{proof}
Let $j\colon \mathrm{SmAff}/S\longhookrightarrow \mathrm{Sm}/S$ and $j'\colon \mathrm{dAff}/S\longhookrightarrow\mathrm{dSch}^{\mathrm{qcqs}}/S$ be the inclusion functors. We apply \hyperref[1.5]{Lemma~\ref*{1.5}} to the inclusions $\mathrm{SmAff}/S\subseteq \mathrm{Sm}^{\mathrm{aff}\text{-}\Delta}/S\subseteq \mathrm{Sm}/S$ and $\mathrm{dAff}/S\subseteq \mathrm{dSch}^{\mathrm{aff}\text{-}\Delta,\mathrm{qc}}/S\subseteq \mathrm{dSch}^{\mathrm{qcqs}}/S$. Conditions (1) and (2) of \hyperref[1.5]{Lemma~\ref*{1.5}} hold for each inclusion, since each subcategory is closed under the fiber products of Nisnevich covers, and every Nisnevich cover of an object of the smaller category can be refined by one in it (cover each member by affine opens). Condition (3) holds for the first inclusion of each chain: cover $X$ by affine opens $U_i$, which lie in the smaller category. Since $X$ has affine diagonal, for $U,V\to X$ with $U,V$ affine, $U\times_X V\simeq(U\times V)\times_{X\times X}X$ is affine, where the products are taken over $\mathrm{Spec}(\mathbb{Z})$; by induction, so are all finite fiber products $U_{i_0}\times_X\cdots\times_X U_{i_n}$. It holds for the second inclusion of each chain by covering $X$ with affine opens: their finite intersections are open in an affine scheme, hence have affine diagonal, and are quasi-compact since $X$ is quasi-separated. Composing the two resulting equivalences in each chain, $j^{*}$ and $j'^{*}$ are equivalences between categories of sheaves, with quasi-inverses given by their right adjoints $j_{*}$ and $j'_{*}$, respectively. Applying $j_{*}$ to $j^{*}(K|_{\mathrm{Sm}/S})=K|_{\mathrm{SmAff}/S}$, we get
\[
K|_{\mathrm{Sm}/S}\simeq j_{*}j^{*}(K|_{\mathrm{Sm}/S})=j_{*}(K|_{\mathrm{SmAff}/S})=\mathrm{RKE}_j(K|_{\mathrm{SmAff}/S}),
\]
which proves the first equivalence. Similarly, we have
\[
K|_{\mathrm{dSch}^{\mathrm{qcqs}}/S}\simeq j'_{*}j'^{*}(K|_{\mathrm{dSch}^{\mathrm{qcqs}}/S})=j'_{*}(K|_{\mathrm{dAff}/S})=\mathrm{RKE}_{j'}(K|_{\mathrm{dAff}/S}),
\]
as desired.
\end{proof}

\begin{corollary}\label{1.7}
    Given a derived scheme $S$, for any integer $n\geq 0$, we have equivalences between mapping spaces induced from the restriction functors
    \[
        \mathrm{Map}(K^n|_{\mathrm{Sm}/S},\mathcal{F})\simeq \mathrm{Map}(K^n|_{\mathrm{SmAff}/S}, \mathcal{F}|_{\mathrm{SmAff}/S})
    \]
and
\[
    \mathrm{Map}(K^n|_{\mathrm{dSch}^{\mathrm{qcqs}}/S},\mathcal{G})\simeq \mathrm{Map}(K^n|_{\mathrm{dAff}/S}, \mathcal{G}|_{\mathrm{dAff}/S}),
\]
 where $\mathcal{F}$ is any sheaf on $\mathrm{Sm}/S$ and $\mathcal{G}$ is any sheaf on $\mathrm{dSch}^{\mathrm{qcqs}}/S$.
\end{corollary}
\begin{proof}
    We will prove the first equivalence. The other equivalence can be obtained by the same argument. Being a right adjoint, $\mathrm{RKE}$ commutes with limits. On the other hand, $\mathrm{RKE}$ is an equivalence with quasi-inverse $j^*$, so together with \hyperref[1.6]{Theorem~\ref*{1.6}} we have
\begin{align*}
\mathrm{Map}(K^n|_{\mathrm{Sm}/S},\mathcal{F})&\simeq \mathrm{Map}(\mathrm{RKE}(K|_{\mathrm{SmAff}/S})^n, \mathcal{F})\\
&\simeq \mathrm{Map}(\mathrm{RKE}(K^n|_{\mathrm{SmAff}/S}), \mathcal{F})\\
&\simeq \mathrm{Map}(j^*\mathrm{RKE}(K^n|_{\mathrm{SmAff}/S}),j^* \mathcal{F})\\
&\simeq \mathrm{Map}(K^n|_{\mathrm{SmAff}/S}, \mathcal{F}|_{\mathrm{SmAff}/S}),
\end{align*}
as desired.
\end{proof}

\begin{theorem}\label{1.8}
    Given a derived commutative ring $R$, we have an equivalence between sheaves $L(\mathrm{LKE}(K|_{\mathrm{Sm}/R}))\simeq K|_{\mathrm{dSch}^{\mathrm{qcqs}}/R}$, where the functor $\mathrm{LKE}$ is the left Kan extension functor along the inclusion and $L\colon \mathrm{PSh}(\mathrm{dSch}^{\mathrm{qcqs}}/R)\longrightarrow \mathrm{Shv}(\mathrm{dSch}^{\mathrm{qcqs}}/R)$ is the localization functor.
\end{theorem}

\begin{proof}
Let $i\colon \mathrm{Sm}/R\longhookrightarrow \mathrm{dSch}^{\mathrm{qcqs}}/R$, $i'\colon \mathrm{SmAff}/R\longhookrightarrow \mathrm{dAff}/R$, $j\colon \mathrm{SmAff}/R\longhookrightarrow \mathrm{Sm}/R$, and $j'\colon \mathrm{dAff}/R\longhookrightarrow \mathrm{dSch}^{\mathrm{qcqs}}/R$ be the inclusion functors. We rewrite our statement as $Li_!i^*(K|_{\mathrm{dSch}^{\mathrm{qcqs}}/R})\simeq K|_{\mathrm{dSch}^{\mathrm{qcqs}}/R}$.
\[
\begin{tikzcd}
\mathrm{SmAff}/R \arrow[d, "i'", hook] \arrow[r, "j", hook] & \mathrm{Sm}/R \arrow[d, "i", hook] & \mathrm{Shv}(\mathrm{SmAff}/R)                    & \mathrm{Shv}(\mathrm{Sm}/R) \arrow[l, "j^*"]                            \\
\mathrm{dAff}/R \arrow[r, "j'", hook]                       & \mathrm{dSch}^{\mathrm{qcqs}}/R             & \mathrm{Shv}(\mathrm{dAff}/R) \arrow[u, "i'^{*}"] & \mathrm{Shv}(\mathrm{dSch}^{\mathrm{qcqs}}/R) \arrow[l, "j'^*"] \arrow[u, "i^*"]
\end{tikzcd}
\]
As in the proof of \hyperref[1.6]{Theorem~\ref*{1.6}}, we know that $j^*$ and $j'^{*}$ are equivalences between categories of sheaves. In particular, we have
\[
K|_{\mathrm{dSch}^{\mathrm{qcqs}}/R}\simeq j'_*j'^*(K|_{\mathrm{dSch}^{\mathrm{qcqs}}/R}),\quad\text{or}\quad Lj'_!j'^*(K|_{\mathrm{dSch}^{\mathrm{qcqs}}/R})\simeq K|_{\mathrm{dSch}^{\mathrm{qcqs}}/R}.
\]
By \hyperref[1.3]{Remark~\ref*{1.3}}, we have $i'_!(K|_{\mathrm{SmAff}/R})\simeq K|_{\mathrm{dAff}/R}$, so
\[
Li'_!i'^*j'^*(K|_{\mathrm{dSch}^{\mathrm{qcqs}}/R})\simeq Li'_!(K|_{\mathrm{SmAff}/R})\simeq L(K|_{\mathrm{dAff}/R})\simeq Lj'^*(K|_{\mathrm{dSch}^{\mathrm{qcqs}}/R}).
\]
Applying $Lj'_!$ to this equivalence, we get
\begin{align}
    Lj'_!Li'_!i'^*j'^*(K|_{\mathrm{dSch}^{\mathrm{qcqs}}/R})\simeq Lj'_!Lj'^*(K|_{\mathrm{dSch}^{\mathrm{qcqs}}/R})\simeq K|_{\mathrm{dSch}^{\mathrm{qcqs}}/R}.
\end{align}
Now consider the exchange transformation
\[
\mathrm{Ex}^*_!\colon Lj_!i'^* \xrightarrow{\text{unit}}  Lj_!i'^*j'^*Lj'_!\simeq Lj_!j^*i^*Lj'_! \xrightarrow{\text{counit}}  i^*Lj'_!,
\]
which is an equivalence since $j^*$ and $j'^*$ are equivalences (\hyperref[1.6]{Theorem~\ref*{1.6}}), so that the unit and the counit are equivalences. Therefore, we have
\begin{align*}
K|_{\mathrm{dSch}^{\mathrm{qcqs}}/R}& \overset{(1)}{\simeq} Lj'_!Li'_!i'^*j'^*(K|_{\mathrm{dSch}^{\mathrm{qcqs}}/R})\simeq Li_!Lj_!i'^*j'^*(K|_{\mathrm{dSch}^{\mathrm{qcqs}}/R})\\
&\overset{\mathrm{Ex}^*_!}{\simeq} Li_!i^*Lj'_!j'^*(K|_{\mathrm{dSch}^{\mathrm{qcqs}}/R})\simeq Li_!i^*(K|_{\mathrm{dSch}^{\mathrm{qcqs}}/R})\\
&=L(\mathrm{LKE}(K|_{\mathrm{Sm}/R})),
\end{align*}
as desired.
\end{proof}

\begin{corollary}\label{1.9}
    Given a derived commutative ring $R$, for any integer $n\geq 0$, we have an equivalence between mapping spaces induced from the restriction functor
    \[
        \mathrm{Map}(K^n|_{\mathrm{dSch}^{\mathrm{qcqs}}/R},\mathcal{F})\simeq \mathrm{Map}(K^n|_{\mathrm{Sm}/R}, \mathcal{F}|_{\mathrm{Sm}/R}),
    \]
   where $\mathcal{F}$ is any sheaf on $\mathrm{dSch}^{\mathrm{qcqs}}/R$.
\end{corollary}
\begin{proof}
    Note that the localization functor $L$ is left exact, so it commutes with finite products. The rest of the argument is the same as for \hyperref[1.4]{Corollary~\ref*{1.4}}.
\end{proof}

\section{Construction of \texorpdfstring{$\lambda$}{lambda}-operations}\label{sec2}
In this section, we construct the $\lambda$-operations (cf.\ \hyperref[2.17]{Definition~\ref*{2.17}}) on algebraic $K$-theory spaces on qcqs derived schemes whose restrictions to affine schemes induce the classical $\lambda$-operations on $K_0$. We first recall the notion of a polynomial functor defined in \autocite{barwick2022ktheorypolynomialfunctors} under the setting of additive $\infty$-categories and stable $\infty$-categories:

\begin{definition}
[{\autocite[Definition 2.4]{barwick2022ktheorypolynomialfunctors}}]\label{2.1}
Let $F\colon \mathcal{A}\longrightarrow \mathcal{B}$ be a functor between additive $\infty$-categories and assume first that $\mathcal{B}$ is idempotent complete. Then:
    \begin{enumerate}
        \item $F$ is called \textit{polynomial} of degree $\leq -1$ if it is the constant functor with value $0$.
        \item $F$ is called \textit{polynomial} of degree $\leq 0$ if it is a constant functor.
        \item Inductively, $F$ is called \textit{polynomial} of degree $\leq n$ if for any $Y\in \mathcal{A}$ the functor
        \[
            (D_{Y}F)(X):=\mathrm{ker}(F(Y\oplus X)\xrightarrow{F(\mathrm{pr}_X)}F(X))
        \]
        is polynomial of degree at most $n-1$. Note that since $\mathcal{B}$ is assumed to be idempotent complete, this kernel exists and is the complementary summand of $F(X)$.
    \end{enumerate}
    We say $F$ is \textit{polynomial} if it is polynomial of degree $\leq n$ for some $n$ and let $\mathrm{Fun}_{\leq n}(\mathcal{A},\mathcal{B})$ denote the full subcategory of polynomial functors of degree $\leq n$.
\end{definition}

\begin{definition}[{\autocite[Definition 2.11]{barwick2022ktheorypolynomialfunctors}}]\label{2.2}
    Let $\mathcal{A}$, $\mathcal{B}$ be stable $\infty$-categories. We say that a functor $F\colon \mathcal{A}\longrightarrow \mathcal{B}$ is \textit{polynomial} of degree $\leq n$ if
    \begin{enumerate}
        \item the underlying functor $\mathrm{Ho}(F)\colon \mathrm{Ho}(\mathcal{A})\longrightarrow \mathrm{Ho}(\mathcal{B})$ is polynomial of degree $\leq n$, and
        \item $F$ preserves finite geometric realizations, i.e., the induced map $|F(X_{\bullet})|\longrightarrow F(|X_{\bullet}|)$ is an equivalence, for any skeletal simplicial object $X_{\bullet}$ in $\mathcal{A}$.
    \end{enumerate}
We write $\mathrm{Fun}_{\leq n}(\mathcal{A},\mathcal{B})$ for the full subcategory of polynomial functors of degree $\leq n$.
\end{definition}

Polynomial functors in the above two senses can be related through the following theorem:

\begin{theorem}[{\autocite[Theorem 2.19]{barwick2022ktheorypolynomialfunctors}}]\label{2.3}
    Let $\mathcal{A}$ be an additive $\infty$-category and $\mathcal{B}$ be a stable $\infty$-category. Let $\mathrm{Stab}^{\mathrm{en}}(\mathcal{A})$ be the stable envelope of $\mathcal{A}$ (cf.\ \autocite[Construction 2.16]{barwick2022ktheorypolynomialfunctors}). Pullback along the functor $\mathcal{A}\longrightarrow \mathrm{Stab}^{\mathrm{en}}(\mathcal{A})$ induces an equivalence of $\infty$-categories
    \[
        \mathrm{Fun}_{\leq n}(\mathcal{A},\mathcal{B})\simeq \mathrm{Fun}_{\leq n}(\mathrm{Stab}^{\mathrm{en}}(\mathcal{A}),\mathcal{B})
    \]
    between polynomial functors $\mathcal{A}\longrightarrow\mathcal{B}$ of degree $\leq n$ in the sense of \hyperref[2.1]{Definition~\ref*{2.1}} and polynomial functors $\mathrm{Stab}^{\mathrm{en}}(\mathcal{A})\longrightarrow\mathcal{B}$ of degree $\leq n$ in the sense of \hyperref[2.2]{Definition~\ref*{2.2}}.
\end{theorem}

We now recall Lurie's construction of derived exterior powers $\mathbf{L}\bigwedge^k_R$ for a derived commutative ring $R$, and show that they induce polynomial functors on $\mathrm{Perf}(R)$, which extend to $\mathrm{Perf}(\mathfrak{X})$ for derived stacks $\mathfrak{X}$ and induce $\lambda$-operations on algebraic $K$-theory of qcqs derived schemes.

\begin{construction}[Derived Exterior Powers, {\autocite[Construction 25.2.2.2]{lurie2018spectral}}]\label{2.4}
Consider the $\infty$-category $\mathrm{dCRMod^{cn}}$ of pairs $(A,M)$ with $A\in \mathrm{dCRing}$ a derived commutative ring and $M\in \mathrm{Mod}(A)^{\mathrm{cn}}$ a connective $A$-module, and let $\mathcal{C}$ be its full subcategory spanned by the pairs $(A,M)$ with $A$ equivalent to a polynomial ring $\mathbb{Z}[x_1,\dots,x_m]$ for some integer $m\geq 0$ and $M$ equivalent to $A^n$ for some $n\geq 0$. Given an integer $k\geq 0$, we define the functor $f\colon \mathcal{C}\longrightarrow \mathcal{C}\subseteq\mathrm{dCRMod^{cn}}$ by sending $(A,M)$ to $(A, \bigwedge_A^k(M))$, where $\bigwedge_A^k(M)$ is the classical exterior power of $M$. By virtue of \autocite[Corollary 25.2.1.3]{lurie2018spectral}, $f$ has an essentially unique extension $F\colon \mathrm{dCRMod^{cn}}\longrightarrow \mathrm{dCRMod^{cn}}$ which commutes with sifted colimits. It can be written as $F(A,M)=(A, \mathrm{\mathbf{L}}\bigwedge^k_A(M))$ for some connective $A$-module $ \mathrm{\mathbf{L}}\bigwedge^k_A(M)$, which we refer to as the \textit{$k$-th derived exterior power}.
\end{construction}

Consider now the $\infty$-category 
\[
    \mathrm{dCRMod}^{\mathrm{cn},(n)}:=\mathrm{dCRMod^{cn}}\times_{\mathrm{dCRing}}\cdots\times_{\mathrm{dCRing}}\mathrm{dCRMod^{cn}}
\]
 of the $n$-fold fiber products whose objects are $(n+1)$-tuples $(A,M_1,\dots,M_n)$ with $A\in \mathrm{dCRing}$ and $M_i\in\mathrm{Mod}(A)^{\mathrm{cn}}$ for all $i$, and let $\mathcal{D}\subseteq \mathrm{dCRMod}^{\mathrm{cn},(n)}$ be the full subcategory spanned by the $(n+1)$-tuples $(A,M_1,\dots,M_n)$ with $A$ equivalent to a polynomial ring $\mathbb{Z}[x_1,\dots,x_m]$ for some integer $m\geq 0$ and $M_i$ equivalent to $A^{n_i}$ for some $n_i\geq 0$. We would like to generalize \autocite[Proposition 25.2.1.2]{lurie2018spectral} and \autocite[Corollary 25.2.1.3]{lurie2018spectral} to $\mathcal{D}\subseteq \mathrm{dCRMod}^{\mathrm{cn},(n)}$:

\begin{prop}\label{2.5}
With the notation above, the inclusion $\mathcal{D}\longhookrightarrow \mathrm{dCRMod}^{\mathrm{cn},(n)}$ extends to an equivalence of $\infty$-categories $\mathcal{P}_{\Sigma}(\mathcal{D})=\mathrm{Fun}^{\times}(\mathcal{D}^{\mathrm{op}},\mathrm{Spc})\longrightarrow \mathrm{dCRMod}^{\mathrm{cn},(n)}$, where the $\infty$-category $\mathrm{Fun}^{\times}(\mathcal{D}^{\mathrm{op}},\mathrm{Spc})$ is the full subcategory of $\mathrm{Fun}(\mathcal{D}^{\mathrm{op}},\mathrm{Spc})$ spanned by finite product preserving functors.
\end{prop}
\begin{proof}
The proof is essentially the same as that of \autocite[Proposition 25.2.1.2]{lurie2018spectral}. We first note that objects in $\mathcal{D}$ are coproducts of finitely many copies of the objects $A=(\mathbb{Z}[x],0,\dots,0)$ and $B_i=(\mathbb{Z},0,\dots,\mathbb{Z},\dots,0)$ where the second $\mathbb{Z}$ is in the $(i+1)$-th component. We can see that $A$ and each $B_i$ corepresent functors $\mathrm{dCRMod}^{\mathrm{cn},(n)}\longrightarrow \mathrm{Spc}$ given by 
\[
(R,M_1,\dots,M_n)\mapsto \Omega^{\infty}R\quad\text{and}\quad(R,M_1,\dots,M_n)\mapsto \Omega^{\infty} M_i\quad\text{for }1\leq i\leq n.
\]
Since these functors preserve sifted colimits, the objects $A$ and $B_i$ are compact and projective, so that objects in $\mathcal{D}$ are compact and projective in $\mathrm{dCRMod}^{\mathrm{cn},(n)}$. It follows from \autocite[Proposition 5.5.8.15(1) and (2)]{lurie2009higher} that the inclusion $i\colon \mathcal{D}\longhookrightarrow \mathrm{dCRMod}^{\mathrm{cn},(n)}$ extends along the Yoneda embedding to a functor $F\colon \mathcal{P}_{\Sigma}(\mathcal{D})\longrightarrow \mathrm{dCRMod}^{\mathrm{cn},(n)}$ which preserves sifted colimits. $F$ is moreover fully faithful by \autocite[Proposition 5.5.8.22]{lurie2009higher}. Since $i$ preserves finite coproducts, the functor $F$ preserves small colimits by \autocite[Proposition 5.5.8.15(3)]{lurie2009higher} which further implies that $F$ admits a right adjoint $G$ by \autocite[Proposition 5.5.2.9]{lurie2009higher}. Thus once we prove that $G$ is conservative, by triangle identity, $G(\varepsilon_Y)\circ \eta_{G(Y)}\simeq \mathrm{id}_{G(Y)}$ where $\eta$ and $\varepsilon$ are unit and counit of the adjunction, respectively. Since $F$ is fully faithful, $\eta_{G(Y)}$ is an equivalence and hence, by conservativity of $G$, $\varepsilon_Y$ is an equivalence, which shows that $F$ is essentially surjective. To show that $G$ is conservative, we first note that for $X\in \mathrm{dCRMod}^{\mathrm{cn},(n)}$, evaluating $G(X)$ at an object $Y$ of $\mathcal{D}$ gives
\begin{align*}
G(X)(Y)&\simeq \mathrm{Map}_{\mathcal{P}_{\Sigma}(\mathcal{D})}(jY,G(X))\simeq \mathrm{Map}_{\mathrm{dCRMod}^{\mathrm{cn},(n)}}(F(jY),X)\\
&\simeq \mathrm{Map}_{\mathrm{dCRMod}^{\mathrm{cn},(n)}}(i(Y),X),
\end{align*}
where $j\colon \mathcal{D}\longrightarrow \mathcal{P}_{\Sigma}(\mathcal{D})$ is the Yoneda embedding. Therefore, the conservative functor
\[
\mathrm{dCRMod}^{\mathrm{cn},(n)}\longrightarrow \mathrm{Spc}^{n+1},\quad (R,M_1,\dots,M_n)\mapsto(\Omega^{\infty}R,\Omega^{\infty}M_1,\dots,\Omega^{\infty}M_n)
\]
factors as $\mathrm{ev}_{(A,B_1,\dots,B_n)}\circ G$, where $\mathrm{ev}_{(A,B_1,\dots,B_n)}\colon \mathcal{P}_{\Sigma}(\mathcal{D})\longrightarrow \mathrm{Spc}^{n+1}$ is the functor sending $H$ to $(H(A),H(B_1),\dots,H(B_n))$. Thus, $G$ is conservative as desired.
\end{proof}

\begin{corollary}\label{2.6}
Using the notation in \hyperref[2.5]{Proposition~\ref*{2.5}}, let $\mathcal{E}$ be an $\infty$-category which admits small sifted colimits, and let $\mathrm{Fun}_{\Sigma}(\mathrm{dCRMod}^{\mathrm{cn},(n)},\mathcal{E})$ be the full subcategory of $\mathrm{Fun}(\mathrm{dCRMod}^{\mathrm{cn},(n)},\mathcal{E})$ spanned by sifted colimits preserving functors. Then we have an equivalence of $\infty$-categories given by the restriction functor
\[
    \mathrm{Fun}_{\Sigma}(\mathrm{dCRMod}^{\mathrm{cn},(n)},\mathcal{E})\longrightarrow \mathrm{Fun}(\mathcal{D},\mathcal{E}).
\]
\end{corollary}
\begin{proof}
By  \autocite[Proposition 5.5.8.15(1)]{lurie2009higher} and \hyperref[2.5]{Proposition~\ref*{2.5}}.
\end{proof}

\begin{corollary}\label{2.7}
Let $R$ be a derived commutative ring and $k\geq 0$ an integer, and consider the $k$-th derived exterior power $\mathbf{L}\bigwedge^k_R$ as a functor from the $\infty$-category of connective perfect $R$-modules $\mathrm{Perf}(R)^{\mathrm{cn}}$ to the $\infty$-category of perfect $R$-modules $\mathrm{Perf}(R)$. Then for any $M_1, M_2\in \mathrm{Perf}(R)^{\mathrm{cn}}$, we have
\[
\mathbf{L}\textstyle\bigwedge^k_R(M_1\oplus M_2)\simeq\displaystyle\bigoplus_{0\leq i\leq k}\Bigl(\mathbf{L}\textstyle\bigwedge^i_R M_1\otimes_R \mathbf{L}\bigwedge^{k-i}_R M_2\Bigr).
\]
\end{corollary}
\begin{proof}
Using the notation in \hyperref[2.5]{Proposition~\ref*{2.5}}, we define two functors $F,G\colon \mathrm{dCRMod}^{\mathrm{cn},(2)}\longrightarrow \mathrm{dCRMod}^{\mathrm{cn}}$ by
\[
F(A,M_1,M_2)=\Bigl(A,\ \mathbf{L}\textstyle\bigwedge^k_A(M_1\oplus M_2)\Bigr)
\]
and
\[
G(A,M_1,M_2)=\Bigl(A,\ \displaystyle\bigoplus_{0\leq i\leq k}\bigl(\mathbf{L}\textstyle\bigwedge^i_A M_1\otimes_A \mathbf{L}\bigwedge^{k-i}_A M_2\bigr)\Bigr).
\]
Note that $F$ and $G$ preserve sifted colimits and restrict to the same functor on $\mathcal{D}$ (cf.\ \autocite[Proposition~25.2.3.4]{lurie2018spectral}). From \hyperref[2.6]{Corollary~\ref*{2.6}}, we see that $F\simeq G$. Evaluating at $(R,M_1,M_2)$ proves the formula.
\end{proof}

\begin{prop}\label{2.8}
For a derived commutative ring $R$ and an integer $k\geq 0$, $\mathbf{L}\bigwedge^k_R$ takes a connective perfect $R$-module to a connective perfect $R$-module.
\end{prop}
\begin{proof}
Let $M$ be a connective perfect $R$-module. Since $\Sigma M$ is again connective and perfect, the $k$-th derived symmetric power $\mathbf{L}\mathrm{Sym}^k_R(\Sigma M)$ (cf.\ \autocite[Construction~25.2.2.1]{lurie2018spectral}) is a perfect $R$-module by \autocite[Proposition~25.2.5.3]{lurie2018spectral}. By \autocite[Proposition~25.2.4.2]{lurie2018spectral}, $\mathbf{L}\bigwedge^k_R(M)\simeq \Omega^k\mathbf{L}\mathrm{Sym}^k_R(\Sigma M)$ in $\mathrm{Mod}_R$. Now $\Sigma M$ is $1$-connective, so $\mathbf{L}\mathrm{Sym}^k_R(\Sigma M)$ is $k$-connective by \autocite[Proposition~25.2.4.1]{lurie2018spectral}. Combining the above facts, we see that $\mathbf{L}\bigwedge^k_R(M)\simeq \Omega^k\mathbf{L}\mathrm{Sym}^k_R(\Sigma M)$ is connective and perfect.
\end{proof}

\begin{corollary}\label{2.9}
For a derived commutative ring $R$ and an integer $k\geq 0$, the $k$-th derived exterior power $\mathbf{L}\bigwedge^k_R\colon \mathrm{Perf}(R)^{\mathrm{cn}}\longrightarrow \mathrm{Perf}(R)$ is polynomial of degree $\leq k$ in the sense of \hyperref[2.1]{Definition~\ref*{2.1}}.
\end{corollary}
\begin{proof}
We prove by induction on $k$ that $\mathbf{L}\bigwedge^k_R$ is polynomial of degree $\leq k$. For $k=0$, $\mathbf{L}\bigwedge^0_R$ is constant, and hence polynomial of degree $\leq 0$. Suppose the statement holds for $k<n$. Then for $k=n$, given $E,F\in \mathrm{Perf}(R)^{\mathrm{cn}}$, we have by \hyperref[2.7]{Corollary~\ref*{2.7}} and its naturality in $M_1, M_2$
\begin{align*}
        D_{E}\mathbf{L}\bigwedge\nolimits^{n}_{R}(F)&=\ker\Bigl(\mathbf{L}\bigwedge\nolimits^n_R(E\oplus F)\longrightarrow \mathbf{L}\bigwedge\nolimits^n_R(F)\Bigr)\\
        &\simeq \ker\Bigl(\bigoplus\limits_{0\leq i\leq n}\bigl(\mathbf{L}\bigwedge\nolimits^i_R E\otimes_R \mathbf{L}\bigwedge\nolimits^{n-i}_R F\bigr)\longrightarrow \mathbf{L}\bigwedge\nolimits^n_R(F)\Bigr)\\
        &\simeq \bigoplus\limits_{1\leq i\leq n}\bigl(\mathbf{L}\bigwedge\nolimits^i_R E\otimes_R\mathbf{L}\bigwedge\nolimits^{n-i}_R F\bigr),
    \end{align*}
which is polynomial of degree $\leq n-1$: by the induction hypothesis $\mathbf{L}\bigwedge^{n-i}_R$ has degree $\leq n-i$, and tensoring with the fixed module $\mathbf{L}\bigwedge^i_R E$ and taking finite direct sums preserve this bound.
\end{proof}

We then extend derived exterior powers $\mathbf{L}\bigwedge^k$ constructed in \hyperref[2.4]{Construction~\ref*{2.4}} from derived affine schemes to derived stacks (cf.\ \autocite[Definition 2.15]{khan2025introduction}) and show that they are polynomial in the sense of \hyperref[2.2]{Definition~\ref*{2.2}}.

\begin{construction}[Derived Exterior Powers on $\mathrm{Perf}(\mathfrak{X})$]\label{2.10}
For a derived commutative ring $R$ and an integer $k\geq 0$, we proved in \hyperref[2.9]{Corollary~\ref*{2.9}} that $\mathbf{L}\bigwedge^k_R\colon \mathrm{Perf}(R)^{\mathrm{cn}}\longrightarrow \mathrm{Perf}(R)$ is polynomial of degree $\leq k$ in the sense of \hyperref[2.1]{Definition~\ref*{2.1}}. Note that the stable envelope of the additive $\infty$-category of finitely generated projective $R$-modules $\mathrm{Proj}_R^{\mathrm{fg}}$ is $\mathrm{Perf}(R)$, so after applying \hyperref[2.3]{Theorem~\ref*{2.3}} to the restriction of $\mathbf{L}\bigwedge^k_R$ to $\mathrm{Proj}_R^{\mathrm{fg}}$, we obtain a polynomial functor $\mathbf{L}\bigwedge^k_R\colon \mathrm{Perf}(R)\longrightarrow \mathrm{Perf}(R)$ of degree $\leq k$ in the sense of \hyperref[2.2]{Definition~\ref*{2.2}}. Note that $\mathbf{L}\bigwedge^k_R$ is natural in $R$, so we indeed have a natural transformation $\mathbf{L}\bigwedge^k\colon \mathrm{Perf}(-)\longrightarrow \mathrm{Perf}(-)$, where $\mathrm{Perf}(-)$ is considered as a functor from $\mathrm{dCRing}$ to the $\infty$-category of small $\infty$-categories $\mathrm{Cat}_{\infty}$. Let $\mathrm{dStk}$ be the category of derived stacks. After right Kan extension along $\mathrm{dCRing}=\mathrm{dAff^{op}}\longhookrightarrow\mathrm{dStk^{op}}$, we obtain the $k$-th derived exterior power $\mathbf{L}\bigwedge^k_\mathfrak{X}\colon \mathrm{Perf}(\mathfrak{X})\longrightarrow \mathrm{Perf}(\mathfrak{X})$ which is natural in $\mathfrak{X}\in \mathrm{dStk^{op}}$.
\end{construction}

We recall the notion of $n$-excisivity, introduced by Goodwillie in \autocite[]{goodwillie1991calculus}.

\begin{definition}\label{2.11}
Let $\Delta^1$ denote the standard simplicial $1$-simplex and $\mathcal{C}$ be a small stable $\infty$-category. An $(n+1)$-\textit{cube} in $\mathcal{C}$ is a functor $f\colon (\Delta^1)^{n+1}\longrightarrow \mathcal{C}$. We say that an $(n+1)$-cube is \textit{strongly coCartesian} if every $2$-dimensional face is a pushout square, and that it is \textit{coCartesian} if it is a colimit diagram.
\end{definition}

\begin{definition}[{\autocite[Definition 3.1]{goodwillie1991calculus}}]\label{2.12}
Let $\mathcal{C,D}$ be small stable $\infty$-categories and $F\colon \mathcal{C}\longrightarrow\mathcal{D}$ be a functor. For an integer $n\geq 0$, we say that $F$ is $n$-\textit{excisive} if $F$ takes strongly coCartesian $(n+1)$-cubes to coCartesian $(n+1)$-cubes.
\end{definition}

\begin{prop}[{\autocite[Proposition 2.15]{barwick2022ktheorypolynomialfunctors}}]\label{2.13}
Let $\mathcal{C,D}$ be small stable $\infty$-categories. Then a functor $F\colon \mathcal{C}\longrightarrow\mathcal{D}$ is polynomial of degree $\leq n$ in the sense of \hyperref[2.2]{Definition~\ref*{2.2}} if and only if $F$ is $n$-excisive.
\end{prop}

\begin{prop}\label{2.14}
Let $\mathfrak{X}$ be a derived stack and $k\geq 0$ be an integer. Then $\mathbf{L}\bigwedge^k_\mathfrak{X}\colon \mathrm{Perf}(\mathfrak{X})\longrightarrow \mathrm{Perf}(\mathfrak{X})$ is polynomial of degree $\leq k$ in the sense of \hyperref[2.2]{Definition~\ref*{2.2}}.
\end{prop}

\begin{proof}
By \hyperref[2.13]{Proposition~\ref*{2.13}}, it is enough to show that $\mathbf{L}\bigwedge^k_\mathfrak{X}$ is $k$-excisive. Consider the commutative diagram
\[
\begin{tikzcd}
\mathrm{Perf}(\mathfrak{X}) \arrow[r, "i^*"] \arrow[d, "\mathbf{L}\bigwedge^k_\mathfrak{X}"] & \mathrm{Perf}(U) \arrow[d, "\mathbf{L}\bigwedge^k_U"] \\
\mathrm{Perf}(\mathfrak{X}) \arrow[r, "i^*"]                            & \mathrm{Perf}(U)
\end{tikzcd}
\]
where $i\colon U\longrightarrow \mathfrak{X}$ is a morphism in $\mathrm{dStk}$ with $U\in\mathrm{dAff}$. For any strongly coCartesian $(k+1)$-cube $Q$ in $\mathrm{Perf}(\mathfrak{X})$, since $i^*$ is exact, $i^*(Q)$ is again strongly coCartesian. By \hyperref[2.10]{Construction~\ref*{2.10}}, $\mathbf{L}\bigwedge^k_U$ is polynomial of degree $\leq k$, hence $k$-excisive by \hyperref[2.13]{Proposition~\ref*{2.13}}, so $i^*(\mathbf{L}\bigwedge^k_\mathfrak{X}(Q))\simeq\mathbf{L}\bigwedge^k_U(i^*(Q))$ is coCartesian. This is true for any $i\colon U\longrightarrow\mathfrak{X}$ with $U\in\mathrm{dAff}$. Since $\mathrm{Perf}(\mathfrak{X})\simeq\lim_{U\to\mathfrak{X}}\mathrm{Perf}(U)$, the functors $i^*$ are jointly conservative; as each $i^*$ is exact, we see that $\mathbf{L}\bigwedge^k_\mathfrak{X}(Q)$ is coCartesian. Therefore, $\mathbf{L}\bigwedge^k_\mathfrak{X}$ is $k$-excisive. Applying \hyperref[2.13]{Proposition~\ref*{2.13}} again, we conclude that $\mathbf{L}\bigwedge^k_\mathfrak{X}$ is polynomial of degree $\leq k$.
\end{proof}

\begin{construction}\label{2.15}
Applying \autocite[Theorem 1.1]{barwick2022ktheorypolynomialfunctors} to $\mathbf{L}\bigwedge^k_\mathfrak{X}\colon \mathrm{Perf}(\mathfrak{X})\longrightarrow \mathrm{Perf}(\mathfrak{X})$, we obtain operations $\lambda^k_\mathfrak{X}\colon K(\mathfrak{X})\longrightarrow K(\mathfrak{X})$ such that $\pi_0\lambda^k_\mathfrak{X}([E])=[\mathbf{L}\bigwedge^k_\mathfrak{X}(E)]$ for $E\in \mathrm{Perf}(\mathfrak{X})$. These operations are natural in $\mathfrak{X}\in\mathrm{dStk}$. We will use the notation $\lambda^k$ when we consider it as a natural transformation. 
\end{construction}

\begin{example}\label{2.16}
Let $\mathfrak{X} = [X/G]$ be a quotient stack. For each $k \geq 0$, we have an operation
\[
  \lambda^k_{X,G} \colon K_G(X) \longrightarrow K_G(X)
\]
on the $G$-equivariant $K$-theory of $X$.
\end{example}

Recall that for a derived scheme $X$, the direct sum and the tensor product on $\mathrm{Perf}(X)$ make $K(X)$ an $\mathbb{E}_\infty$-ring space, that is, a commutative algebra object in grouplike $\mathbb{E}_\infty$-spaces \autocite[Definition~7.1 and Example~7.2(ii)]{gepner2015universality}, naturally in $X$.

\begin{definition}\label{2.17}
Let $X$ be an $\mathbb{E}_{\infty}$-ring space with the addition $\mu_{+}$, the additive inverse $\iota$, and the multiplication $\mu_{\times}$. We say $X$ is a $\lambda$-\textit{ring} if it is equipped with a sequence of morphisms $\lambda^k\colon X \longrightarrow X$ for $k\geq 0$, called $\lambda$-\textit{operations}, satisfying the following axioms up to homotopy:
\begin{enumerate}
\item $\lambda^0\simeq c_1$, and $\lambda^1\simeq \mathrm{id}$, where $c_1\colon X\longrightarrow X$ is the constant operation with value the multiplicative unit.
\item $\lambda^n\circ c_1\simeq c_0$ for $n\geq 2$, where $c_0\colon X\longrightarrow X$ is the constant operation with value the additive unit.
\item $\lambda^n\circ \mu_{+}\simeq \mu_{+}^{(n+1)}\circ (\mu_{\times}\circ (\lambda^0\times\lambda^n), \mu_{\times}\circ (\lambda^1\times\lambda^{n-1}),\dots,\mu_{\times}\circ (\lambda^n\times\lambda^0))$, where $\mu_{+}^{(r)}\colon X^r\longrightarrow X$ denotes the sum of $r$ terms.
\item $\lambda^n\circ \mu_{\times}\simeq P_n(\lambda^1\circ\pi_1,\lambda^2\circ\pi_1,\dots, \lambda^n\circ\pi_1,\lambda^1\circ\pi_2,\lambda^2\circ\pi_2,\dots, \lambda^n\circ\pi_2)$, where $\pi_1,\pi_2\colon X^2\longrightarrow X$ are projections to the first and second factors, respectively.
\item $\lambda^n\circ \lambda^m\simeq P_{n,m}(\lambda^1,\lambda^2,\dots,\lambda^{mn})$.
\end{enumerate}
Here $P_n$ and $P_{n,m}$ are polynomials with integer coefficients, defined as follows. Let $e_1,\dots,e_{mn}$ be elementary symmetric polynomials in variables $x_1,\dots,x_{mn}$. Then $P_{n,m}$ is the unique polynomial with $nm$ variables such that the coefficient of $t^n$ in the polynomial
\[
    \prod_{1\leq i_1<\cdots<i_m\leq mn}(1+tx_{i_1}\cdots x_{i_m})
\]
is $P_{n,m}(e_1,\dots,e_{mn})$; let $g_1,\dots,g_n$ be elementary symmetric polynomials in variables $y_1,\dots,y_{n}$ and $f_1,\dots,f_n$ be elementary symmetric polynomials in variables $z_1,\dots,z_{n}$. Then $P_n$ is the unique polynomial with $2n$ variables such that the coefficient of $t^n$ in the polynomial
\[
    \prod_{1\leq i,j\leq n}(1+ty_i z_j)
\]
is $P_n(g_1,\dots,g_n,f_1,\dots,f_n)$. In our formulation, we replace $+$, $-$, and $\times$ by $\mu_{+}$, $\iota$, and $\mu_{\times}$, respectively.
\end{definition}

\begin{remark}\label{2.17a}
In \hyperref[2.17]{Definition~\ref*{2.17}}, each $\simeq$ says that two maps are homotopic, and we do not require any coherence among these homotopies. In other words, $X$ is a $\lambda$-ring in the homotopy category of spaces. Since $\pi_0$ preserves finite products, $\pi_0(X)$ is then a $\lambda$-ring in the usual sense. The same definition makes sense for the sheaf $K$, with $\mathcal{H}_s(\mathrm{dSch}^{\mathrm{qcqs}})$ in place of the homotopy category of spaces.
\end{remark}

\begin{lemma}\label{2.18}
Let $X = \mathrm{Spec}(R)$ be a derived affine scheme. For each $k \geq 0$, the map $\pi_0\lambda^k_X\colon K_0(R)\longrightarrow K_0(R)$ induced by the operation $\lambda^k_X$ of \hyperref[2.15]{Construction~\ref*{2.15}} coincides with the classical $\lambda$-operation $\lambda_{\mathrm{cl}}^k$ on $K_0(\pi_0 R)$, under the identification $K_0(R) \cong K_0(\pi_0 R)$ of \autocite[Theorem~9.53]{blumberg2013universal}.
\end{lemma}
\begin{proof}
In this proof, we use the notion of polynomial maps from an abelian monoid to an abelian group in the sense of \autocite[Definition~3.1]{barwick2022ktheorypolynomialfunctors}, which goes back to \autocite{passi1974polynomial}. Since $\mathbf{L}\bigwedge^k_R$ is polynomial by \hyperref[2.14]{Proposition~\ref*{2.14}}, \autocite[Proposition~3.7]{barwick2022ktheorypolynomialfunctors} gives a polynomial map $K_0(R)\longrightarrow K_0(R)$ with $[E]\mapsto[\mathbf{L}\bigwedge^k_R E]$. It equals $\pi_0\lambda^k_X$ by \hyperref[2.15]{Construction~\ref*{2.15}}, since every class in $K_0(R)$ is the class of an object: $[A]-[B]=[A\oplus\Sigma B]$. In particular, $\pi_0\lambda^k_X$ is a polynomial map. On the other hand, the classical $\lambda$-operation $\lambda_{\mathrm{cl}}^k$ on $K_0(\pi_0 R)$ is a polynomial map by induction on $k$ and the axioms of $\lambda$-operations. Since $K_0$ of a derived affine scheme is the group completion of the monoid of isomorphism classes of vector bundles, and both $\pi_0\lambda^k_X$ and $\lambda^k_{\mathrm{cl}}$ are polynomial maps, \autocite[Proposition~1.6]{joukhovitski2000k} implies that they are determined by their values on $\mathrm{Vect}(R)$ and $\mathrm{Vect}(\pi_0 R)$, respectively. It therefore suffices to show that, for every $E \in \mathrm{Vect}(R)$, the classes
\[
  \pi_0\lambda^k_X([E]) = \bigl[\mathbf{L}\textstyle\bigwedge^k_R E\bigr]
  \quad\text{and}\quad
  \lambda^k_{\mathrm{cl}}([\pi_0 R \otimes_R E]) = \bigl[\textstyle\bigwedge^k_{\pi_0 R}(\pi_0 R \otimes_R E)\bigr]
\]
correspond under the identification $K_0(R) \cong K_0(\pi_0 R)$, where $\bigwedge^k_{\pi_0 R}$ denotes the classical exterior power. Since this identification is induced by base change along $R \to \pi_0 R$, this amounts to showing that
\[
  \bigl[\pi_0 R \otimes_R \mathbf{L}\textstyle\bigwedge^k_R E\bigr] = \bigl[\textstyle\bigwedge^k_{\pi_0 R}(\pi_0 R \otimes_R E)\bigr] \quad \text{in } K_0(\pi_0 R),
\]
which follows from \autocite[Propositions~25.2.3.1 and 25.2.3.4(2)]{lurie2018spectral}.
\end{proof}

\begin{prop}\label{2.19}

The maps $\lambda^k|_{\mathrm{SmAff}}$ for $k \geq 0$ constructed in \hyperref[2.15]{Construction~\ref*{2.15}} are $\lambda$-operations on $K|_{\mathrm{SmAff}} \in \mathrm{Shv}(\mathrm{SmAff})$ with respect to the ring structure induced by direct sum and tensor product. Moreover, this ring structure and these $\lambda$-operations agree with the restrictions of those of \autocite[Theorem~2.3.1]{riou2010algebraic}.

\end{prop}
\begin{proof}
We will denote Riou's $\lambda$-operations on $K|_{\mathrm{Sm^{sep,ft}}}$ by $\lambda^k_{\mathrm{Riou}}$ and show that their restrictions agree with $\lambda^k|_{\mathrm{SmAff}}$ in \hyperref[2.15]{Construction~\ref*{2.15}}. Since $K$-theory is $\mathbb{A}^1$-invariant on regular schemes, operations on $K|_{\mathrm{SmAff}}\in\mathcal{H}(\mathrm{SmAff})$ give rise to operations on $K|_{\mathrm{SmAff}}\in\mathrm{Shv}(\mathrm{SmAff})$. Restricting the operations in \autocite[Theorem~2.3.1]{riou2010algebraic} gives rise to a $\lambda$-ring structure on $K|_{\mathrm{SmAff}}\in\mathrm{Shv}(\mathrm{SmAff})$. On the other hand, by \hyperref[2.18]{Lemma~\ref*{2.18}}, the operations $\lambda^k|_{\mathrm{SmAff}}$ constructed in \hyperref[2.15]{Construction~\ref*{2.15}} induce maps on $K_0$ that agree with the usual $\lambda$-operations. By the comparison theorem \hyperref[1.5]{Lemma~\ref*{1.5}}, we have an equivalence between mapping spaces $\mathrm{Map}(K^n|_{\mathrm{SmAff}},K|_{\mathrm{SmAff}})$ and $\mathrm{Map}(K^n|_{\mathrm{Sm^{sep,ft}}},K|_{\mathrm{Sm^{sep,ft}}})$ for every $n\geq 0$. Together with \autocite[Theorem~1.1.4]{riou2010algebraic}, it suffices to check $\pi_0\lambda^k|_{\mathrm{Sm^{sep,ft}}}=\pi_0\lambda^k_{\mathrm{Riou}}$ on $\mathrm{Sm^{sep,ft}}$. By \autocite[Theorem~1.2.4]{riou2010algebraic}, for a given $X\in\mathrm{Sm^{sep,ft}}$, there is an affine torsor $p\colon T\longrightarrow X$ with $T\in\mathrm{SmAff}$. $\mathbb{A}^1$-invariance of $K$-theory on regular schemes then gives an isomorphism $p^*\colon K_0(X)\longrightarrow K_0(T)$. By naturality of the operations $\pi_0\lambda^k|_{\mathrm{Sm^{sep,ft}}}$ and $\pi_0\lambda^k_{\mathrm{Riou}}$, we see that, when evaluated at $X$, these two operations are determined by their values at $T$, where both agree with the usual $\lambda$-operation on $K_0(T)$. Therefore, $\pi_0\lambda^k|_{\mathrm{Sm^{sep,ft}}}=\pi_0\lambda^k_{\mathrm{Riou}}$ when evaluated at any object $X\in\mathrm{Sm^{sep,ft}}$, as desired.

Likewise, $\mu_+$ and $\mu_\times$ induce the usual addition and multiplication on $K_0$, as do the addition and multiplication of \autocite[Theorem~2.3.1]{riou2010algebraic}, so they agree with Riou's by \autocite[Theorem~1.1.4]{riou2010algebraic} with $n=2$. The units agree by the case $n=0$, since both give $0$ and $1$ in $K_0$; hence so do the additive inverses, which are determined by the addition and the additive unit.
\end{proof}

\begin{prop}\label{2.20}
Let $\{\lambda^k|_{\mathrm{SmAff}}\}_{k\geq 0}$ be $\lambda$-operations on $K|_{\mathrm{SmAff}}$. Then after applying extension functors in \hyperref[1.3]{Remark~\ref*{1.3}}, \hyperref[1.6]{Theorem~\ref*{1.6}}, and \hyperref[1.8]{Theorem~\ref*{1.8}} to $\{\lambda^k|_{\mathrm{SmAff}}\}_{k\geq 0}$, we get $\lambda$-operations on $K|_{\mathrm{dAff}}$, $K|_{\mathrm{Sm}}$, and $K|_{\mathrm{dSch}^{\mathrm{qcqs}}}$, respectively. Moreover, the extensions of $\{\lambda^k|_{\mathrm{SmAff}}\}_{k\geq 0}$ are equivalent to the corresponding restrictions of the operations $\{\lambda^k\}_{k \geq 0}$ of \hyperref[2.15]{Construction~\ref*{2.15}}.
\end{prop}

\begin{proof}
Those extension functors are $\mathrm{LKE}$, $\mathrm{RKE}$, and $L(\mathrm{LKE})$, respectively. It is enough to prove the claim for the extension $\mathrm{RKE}\colon \mathrm{Shv}(\mathrm{SmAff})\longrightarrow\mathrm{Shv}(\mathrm{Sm})$. The other extensions can be proved by the same argument.

We also denote by $\mu_{+},\mu_{\times}\colon K^2|_{\mathrm{SmAff}}\longrightarrow K|_{\mathrm{SmAff}}$ and $\iota\colon K|_{\mathrm{SmAff}}\longrightarrow K|_{\mathrm{SmAff}}$ the restrictions of the addition, the multiplication, and the additive inverse introduced before \hyperref[2.17]{Definition~\ref*{2.17}}. Now we consider $\lambda$-operations $\lambda^k|_{\mathrm{SmAff}}$ for $k\geq 0$. By \hyperref[1.7]{Corollary~\ref*{1.7}}, the extensions of the operations $\mu_{+}$, $\iota$, and $\mu_\times$ are the addition, the additive inverse, and the multiplication on $K|_{\mathrm{Sm}}$. Therefore, by functoriality and the fact that $\mathrm{RKE}$ commutes with finite products, applying $\mathrm{RKE}$ to the axioms in \hyperref[2.17]{Definition~\ref*{2.17}} gives us the corresponding axioms for $\mathrm{RKE}(\lambda^k|_{\mathrm{SmAff}})\colon K|_{\mathrm{Sm}}\longrightarrow K|_{\mathrm{Sm}}$. This shows that $\{\mathrm{RKE}(\lambda^k|_{\mathrm{SmAff}})\}_{k\geq 0}$ are $\lambda$-operations. Moreover, $\{\mathrm{RKE}(\lambda^k|_{\mathrm{SmAff}})\}_{k\geq 0}$ are equivalent to $\{\lambda^k|_{\mathrm{Sm}}\}_{k\geq 0}$ by the equivalence in \hyperref[1.7]{Corollary~\ref*{1.7}}.
\end{proof}

With $\lambda$-operations we can define Adams operations and $\gamma$-operations:

\begin{definition}\label{2.21}
Let $\{\lambda^k|_{\mathrm{dSch}^{\mathrm{qcqs}}}\}_{k\geq 0}$ be $\lambda$-operations obtained in \hyperref[2.20]{Proposition~\ref*{2.20}}. Using the notation in \hyperref[2.17]{Definition~\ref*{2.17}}, we define Adams operations $\{\psi^k\}_{k\geq 1}$ on $K|_{\mathrm{dSch}^{\mathrm{qcqs}}}$ by $\psi^1=\mathrm{id}$ and for $k\geq 2$
\[
\psi^k=\mu_{+}^{(k)}\circ(\mu_{\times}\circ (\lambda^1,\psi^{k-1}),\iota\circ\mu_{\times}\circ(\lambda^2,\psi^{k-2}),\dots,\iota^{(k)}\circ\mu_{\times}\circ(\lambda^{k-1},\psi^{1}),\iota^{(k+1)}\circ k\lambda^k),
\]
where $\iota^{(r)}$ denotes the $r$-fold composite of $\iota$, and define $\gamma$-operations $\{\gamma^k\}_{k\geq 0}$ on $K|_{\mathrm{dSch}^{\mathrm{qcqs}}}$ by $\gamma^0=c_1$, $\gamma^1=\mathrm{id}$ and for $k\geq 2$
\[\gamma^k=\mu_{+}^{(k)}\circ (\lambda^k,\tbinom{k-1}{1}\lambda^{k-1},\dots,\tbinom{k-1}{k-2}\lambda^2,\mathrm{id}).\]
\end{definition}

\begin{prop}\label{2.22}
Let $\{\psi^k\}_{k\geq 1}$ be Adams operations defined in \hyperref[2.21]{Definition~\ref*{2.21}}. With the notation in \hyperref[2.17]{Definition~\ref*{2.17}}, we have
\begin{enumerate}
\item $\psi^k\circ \mu_+\simeq \mu_+\circ (\psi^k\circ \pi_1,\psi^k\circ \pi_2)$;
\item $\psi^k\circ \mu_\times\simeq \mu_\times\circ  (\psi^k\circ \pi_1,\psi^k\circ \pi_2)$;
\item $\psi^k\circ c_1\simeq c_1$;
\item $\psi^k\circ \psi^l\simeq \psi^{kl}$;
\item For any $X\in \mathrm{dSch^{qcqs}}$ and any line bundle $\mathcal{L}$ on $X$, $\psi^k([\mathcal{L}])=[\mathcal{L}^{\otimes k}]$ in $K_0(X)$. In particular, we have $\psi^k(\beta)=k\beta$ where $\beta=1-[\mathcal{O}(-1)]\in K_0(\mathbb{P}^1_X)$.
\end{enumerate}
\end{prop}
\begin{proof}
For any $\mathcal{F}\in \mathrm{Shv(dSch^{qcqs})}$, we denote the Hom-set of $\mathcal{F}$ and $K$ in $\mathcal{H}_s(\mathrm{dSch^{qcqs}})$ by $[\mathcal{F},K]$ with the commutative ring structure induced from $K$. For any morphism $\phi\colon K\longrightarrow K$, we define $\phi_*\colon [\mathcal{F},K]\longrightarrow [\mathcal{F},K]$ by $f\mapsto \phi\circ f$. Let $\{\lambda^k\}_{k\geq 0}$ be $\lambda$-operations constructed in this section. Then $[\mathcal{F},K]$ with $\{\lambda^k_*\}_{k\geq 0}$ forms a $\lambda$-ring by definition. Using these $\lambda$-operations we define Adams operations $\psi^k_{[\mathcal{F},K]}$ analogously to \hyperref[2.21]{Definition~\ref*{2.21}} but in terms of rings (cf.\ \autocite[Ch II, \S 4]{weibel2013k}). Then $\psi^k_{[\mathcal{F},K]}$ satisfies the usual properties of Adams operations on a $\lambda$-ring. In particular, $\psi^k_{[\mathcal{F},K]}$ are ring homomorphisms and satisfy $\psi^k_{[\mathcal{F},K]}\circ\psi^l_{[\mathcal{F},K]}=\psi^{kl}_{[\mathcal{F},K]}$. From the definition of $\lambda^k_*$ and the ring structure of $[\mathcal{F},K]$, we see that $\psi^k_{[\mathcal{F},K]}$ agrees with $\psi^k_*$, so properties $(1)$--$(4)$ hold.

Given  $X\in \mathrm{dSch^{qcqs}}$ and a line bundle $\mathcal{L}$ on $X$, we have $\lambda^j([\mathcal{L}])=[\mathbf{L}\bigwedge^j\mathcal{L}]$ by construction. By \autocite[Corollary 25.2.3.2]{lurie2018spectral}, we see that $\mathbf{L}\bigwedge^j\mathcal{L}$ is equivalent to $\mathcal{O}_X$ if $j=0$, to $\mathcal{L}$ if $j=1$, and to $0$ otherwise. Therefore, from the definition of Adams operations $\psi^k$, we have $\psi^k([\mathcal{L}])=\mu_+^{(k)}(\mu_\times(\mathcal{L},\psi^{k-1}(\mathcal{L})),0,\dots,0)$. Inductively, we have $\psi^k([\mathcal{L}])=[\mathcal{L}^{\otimes k}]$ in $K_0(X)$. In particular, using the relation $\beta^2=0$ in $K_0(\mathbb{P}^1_X)$ and what we proved in this proposition, we have 
\begin{align*}
\psi^k(\beta)&=\psi^k(1)-\psi^k([\mathcal{O}(-1)])=1-[\mathcal{O}(-1)]^k\\
&=1-(1-\beta)^k=k\beta.\qedhere
\end{align*}
\end{proof}

\section{Comparison with stable Adams operations}\label{sec3}

In \hyperref[sec2]{Section~\ref*{sec2}}, we constructed the $\lambda$-operations and Adams operations unstably. In this section we compare them, after inverting $k$, with the stable Adams operations of \autocite[Example 9.6]{annala2024atiyahdualitymotivicspectra}. This requires a non-$\mathbb{A}^1$-invariant version of motivic spectra. To this end, we study a stable $\infty$-category $\mathrm{MS}_S$ of motivic spectra over a derived scheme $S$ developed by Annala, Hoyois, and Iwasa in a series of papers \autocite{annala2024atiyahdualitymotivicspectra,annala2025motivicspectrauniversalityktheory,annala2025algebraic}. We first recall the definition of $\mathrm{MS}_S$, given in \autocite{annala2024atiyahdualitymotivicspectra} using Nisnevich sheaves and in \autocite{annala2025algebraic} using Zariski sheaves:

\begin{definition}\label{3.1}
    Given a derived scheme $S$, let $\mathrm{Shv_{ebu}}(\mathrm{dSm}/S)$ and $\mathrm{Shv_{ebu}}(\mathrm{dSm}/S, \mathrm{Sp})$ be the $\infty$-categories of sheaves of spaces and of sheaves of spectra, respectively, on smooth derived $S$-schemes satisfying elementary blow-up excision (cf.\ \autocite[Definition 3.3.1]{annala2025motivicspectrauniversalityktheory} and \autocite[Definition 2.1]{annala2025algebraic}). We will write
    \[
        \mathrm{MS}_S=\mathrm{Sp}_{\mathbb{P}^1}(\mathrm{Shv_{ebu}}(\mathrm{dSm}/S, \mathrm{Sp})),
    \]
    and 
\[
    \mathrm{MS}^{\mathrm{un}}_S=\mathrm{Sp}_{\mathbb{P}^1}(\mathrm{Shv_{ebu}}(\mathrm{dSm}/S)_*)
\]
for the $\infty$-category of $\mathbb{P}^1$-spectra (cf.\ \autocite[Definition 1.3.8]{annala2025motivicspectrauniversalityktheory}) in $\mathrm{Shv_{ebu}}(\mathrm{dSm}/S, \mathrm{Sp})$, and in pointed objects of $\mathrm{Shv_{ebu}}(\mathrm{dSm}/S)$, respectively, where $\mathbb{P}^1$ is the projective line pointed at $\infty$. We refer to objects in $\mathrm{MS}_S$ as \textit{motivic spectra} over $S$.
\end{definition}

\begin{remark}[{\autocite[Proposition 1.3.14]{annala2025motivicspectrauniversalityktheory}}]\label{3.2} The $\infty$-categories $\mathrm{MS}_S$ and $\mathrm{MS}^{\mathrm{un}}_S$ can be obtained by tensor inverting $\mathbb{P}^1$ in $\mathrm{Shv_{ebu}}(\mathrm{dSm}/S, \mathrm{Sp})$ and $\mathrm{Shv_{ebu}}(\mathrm{dSm}/S)_*$, respectively.
    
\end{remark}

Let $\mathcal{C}$ be an $\infty$-category presentably tensored over $\mathrm{Shv}(\mathrm{dSm}/S)$ and assume that $\mathcal{C}$ is compactly generated with $\mathbb{P}^1$ compact in $\mathcal{C}$. We write $\mathcal{C}_{\mathrm{ebu}}$ for the tensor of $\mathcal{C}$ and $\mathrm{Shv}_{\mathrm{ebu}}(\mathrm{dSm}/S)$ over $\mathrm{Shv}(\mathrm{dSm}/S)$ and say an object in $\mathcal{C}$ satisfies elementary blow-up excision if it is in $\mathcal{C}_{\mathrm{ebu}}$. We introduce some definitions and some properties from \autocite[]{annala2025motivicspectrauniversalityktheory} that indicate the relation between elementary blow-up excision and these definitions:

\begin{definition}[{\autocite[5.2.1, Definition~5.2.2, and 5.2.8]{annala2025motivicspectrauniversalityktheory}}]\label{3.3}\
\begin{enumerate}
\item Let $\mathrm{Pic}\colon (\mathrm{dSm}/S)^{\mathrm{op}}\longrightarrow \mathrm{Spc}$ be the sheaf of line bundles, and write $Q(\mathrm{Pic})$ for $\Omega^{\infty}\Sigma^{\infty}(\mathrm{Pic}_+)$. We have the morphism $\beta:=1-[\mathcal{O}(-1)]\colon \mathbb{P}^1\longrightarrow Q(\mathrm{Pic})$, and we call it the \textit{Bott element}.

\item For a $Q(\mathrm{Pic})$-module $E$ in $\mathcal{C}_*$, we say that $E$ satisfies $\mathbb{P}^1$-\textit{periodicity} if the map $\beta\colon E\longrightarrow \Omega_{\mathbb{P}^1}E$ induced by the Bott element is an equivalence.

\item We say that a $Q(\mathrm{Pic})$-module $E$ satisfies the \textit{periodic projective bundle formula} if it satisfies $\mathbb{P}^1$-periodicity and the map
\[
    \sum_{i=1}^{n}\beta^i\colon\bigoplus_{i=1}^{n}E\longrightarrow E^{\mathbb{P}^n}
\]
is an equivalence for every $n\geq 1$.
\end{enumerate}

\end{definition}

\begin{remark}\label{3.4}
    The full subcategory $\mathrm{Mod}_{Q(\mathrm{Pic})}^{\mathrm{ebu}}(\mathcal{C}_*)$
(resp.\ $\mathrm{Mod}_{Q(\mathrm{Pic})}^{\mathbb{P}^1}(\mathcal{C}_*)$,
$\mathrm{Mod}_{Q(\mathrm{Pic})}^{\mathrm{pbf}}(\mathcal{C}_*)$)
of $\mathrm{Mod}_{Q(\mathrm{Pic})}(\mathcal{C}_*)$ consisting of those objects
satisfying elementary blow-up excision (resp.\ $\mathbb{P}^1$-periodicity, the periodic projective bundle formula) is a localization of
$\mathrm{Mod}_{Q(\mathrm{Pic})}(\mathcal{C}_*)$. We denote the corresponding localization functor by $L_{\mathrm{ebu}}$ (resp.\ $L_{\mathbb{P}^1}$, $L_{\mathrm{pbf}}$). Note we have $L_{\mathrm{ebu}}\circ L_{\mathbb{P}^1}\simeq L_{\mathrm{pbf}}$ (cf.\ \autocite[Paragraph 5.2.8]{annala2025motivicspectrauniversalityktheory}).
\end{remark}

\begin{remark}[{\autocite[Remark 5.2.4]{annala2025motivicspectrauniversalityktheory}}]\label{3.5} From the definition of $\mathbb{P}^1$-periodicity, $\mathbb{P}^1$ is tensor invertible in $\mathrm{Mod}_{Q(\mathrm{Pic})}^{\mathbb{P}^1}(\mathcal{C}_*)$, so by \hyperref[3.2]{Remark~\ref*{3.2}} we have an equivalence
\[
    \mathrm{Mod}_{Q(\mathrm{Pic})}^{\mathbb{P}^1}(\mathcal{C}_*)\simeq \mathrm{Sp}_{\mathbb{P}^1}(\mathrm{Mod}_{Q(\mathrm{Pic})}^{\mathbb{P}^1}(\mathcal{C}_*)).
\]
Therefore, every $E$ in $\mathrm{Mod}_{Q(\mathrm{Pic})}^{\mathbb{P}^1}(\mathcal{C}_*)$ admits the $\mathbb{P}^1$-delooping $\Sigma^{\infty}_{\mathbb{P}^1}E$. Moreover, $\Sigma^{\infty}_{\mathbb{P}^1}E$ is orientable, that is, the map $[\mathcal{O}(1)]\otimes \Sigma^{\infty}_{\mathbb{P}^1}E\colon \mathbb{P}^1\otimes \Sigma^{\infty}_{\mathbb{P}^1}E\longrightarrow \mathrm{Pic}\otimes \Sigma^{\infty}_{\mathbb{P}^1}E$ admits a retraction. Hence, by \autocite[Lemma~3.1.7]{annala2025motivicspectrauniversalityktheory}, $\Sigma^{\infty}_{\mathbb{P}^1}E$ is fundamental, i.e., the canonical map $\mathbb{P}^1\otimes \Sigma^{\infty}_{\mathbb{P}^1}E\longrightarrow \Sigma\mathbb{G}_m\otimes \Sigma^{\infty}_{\mathbb{P}^1}E$ admits a retraction.
\end{remark}

The following lemma indicates the relation between elementary blow-up excision and the periodic projective bundle formula.

\begin{lemma}[{\autocite[Lemma~3.3.5 and 5.2.8]{annala2025motivicspectrauniversalityktheory}}]\label{3.6} Let $E$ be a $Q(\mathrm{Pic})$-module in $\mathcal{C}_*$ satisfying $\mathbb{P}^1$-periodicity. Then $E$ satisfies elementary blow-up excision if and only if it satisfies the periodic projective bundle formula.

\end{lemma}

\begin{remark}[$\mathrm{KGL}$]\label{3.7}
For a qcqs derived scheme $S$, there is a motivic spectrum $\mathrm{KGL}$ in $\mathrm{CAlg}(\mathrm{MS}_S)$ representing the Bass algebraic $K$-theory, i.e., for any $X\in\mathrm{dSm}/S$,
\[
K_{2q-p}(X)\simeq\mathrm{KGL}^{p,q}(X):=\pi_0\mathrm{Map}(\Sigma^{\infty}_{\mathbb{P}^1}X_{+},\Sigma^{q}_{\mathbb{P}^1}\Sigma^{p-2q}\mathrm{KGL}).
\]
Consider the Bass $K$-theory spectrum $K^{\mathrm{B}}$ constructed in \autocite[Section 4.5]{cisinski2020a1homotopyinvariancespectralalgebraic} as a $Q(\mathrm{Pic})$-module. It is known that $K^{\mathrm{B}}$ satisfies the periodic projective bundle formula (cf.\ \autocite[Corollary 3.6]{khan2020algebraic}), so by virtue of \hyperref[3.5]{Remark~\ref*{3.5}}, $K^{\mathrm{B}}$ gives rise to an oriented $\mathbb{P}^1$-spectrum $\mathrm{KGL}$ in $\mathrm{Shv}(\mathrm{dSm}/S,\mathrm{Sp})$ satisfying the periodic projective bundle formula. By \hyperref[3.6]{Lemma~\ref*{3.6}}, $K^{\mathrm{B}}$, and hence $\mathrm{KGL}$, satisfies elementary blow-up excision, so $\mathrm{KGL}$ is an object in $\mathrm{MS}_S$. Note that the base change functors take $\mathrm{KGL}$ to $\mathrm{KGL}$.

\end{remark}

\begin{theorem}[{Bass delooping, \autocite[Theorem 1.6, Corollary 4.13]{annala2025algebraic}}]\label{3.8}
    The functor
    \[
        \Omega^{\infty}\colon\mathrm{MS}_S\longrightarrow \mathrm{MS}^{\mathrm{un}}_S
    \]
    induces an equivalence between $\mathrm{MS}_S$ and the full subcategory of fundamental objects in $\mathrm{MS}^{\mathrm{un}}_S$.
\end{theorem}

\begin{remark}\label{3.9}
Applying the functor $\Omega^{\infty}$ from \hyperref[3.8]{Theorem~\ref*{3.8}} to $\mathrm{KGL}$, we obtain $\mathrm{KGL}^{\mathrm{un}}\in\mathrm{MS}^{\mathrm{un}}_S$ representing connective algebraic $K$-theory. Applying $\Omega^{\infty}_{\mathbb{P}^1}$ to $\mathrm{KGL}^{\mathrm{un}}$ then yields the algebraic $K$-theory space.
\end{remark}

 In \autocite[Example 9.6]{annala2024atiyahdualitymotivicspectra}, there is a construction for Adams operations on $\mathrm{KGL}[1/k]$: for any integer $k\geq 1$, they define the map $\tilde{\psi}^k\colon \mathrm{Pic}\longrightarrow \mathrm{Pic}$ by $\mathcal{L}\mapsto\mathcal{L}^{\otimes k}$. The map $\tilde{\psi}^k$ induces a map $\tilde{\psi}^k\colon \Sigma^{\infty}_{\mathbb{P}^1}\mathrm{Pic}_{+}\longrightarrow \Sigma^{\infty}_{\mathbb{P}^1}\mathrm{Pic}_{+}$ in $\mathrm{MS}_S$. The induced map takes the Bott element $\beta=1-[\mathcal{O}(-1)]$ to $k\beta$. It is known that $\Sigma^{\infty}_{\mathbb{P}^1}\mathrm{Pic}_{+}[\beta^{-1}]\simeq \mathrm{KGL}$ (cf.\ \autocite[5.2.8, Remark 5.2.9 and Theorem 5.3.3]{annala2025motivicspectrauniversalityktheory}), so after inverting $k$ and $\beta$, we obtain the map $\tilde{\psi}^k\colon \mathrm{KGL}[1/k]\longrightarrow \mathrm{KGL}[1/k]$. We compare their construction with Adams operations in \hyperref[2.21]{Definition~\ref*{2.21}}:

\begin{prop}\label{3.10}
For every integer $k \geq 1$, the following diagram in $\mathrm{Shv}(\mathrm{dSch}^{\mathrm{qcqs}})$ commutes up to homotopy; it compares, at the level of spaces, the Adams operation $\tilde{\psi}^k$ of \autocite[Example~9.6]{annala2024atiyahdualitymotivicspectra} with the Adams operation $\psi^k$ of \hyperref[2.21]{Definition~\ref*{2.21}}:
\[
\begin{tikzcd}[column sep=huge]
K \arrow[d, "\rho_K"] \arrow[r, "\psi^k"] & K \arrow[d, "\rho_K"] \\
{K[1/k]} \arrow[r, "\Omega^{\infty}_{\mathbb{P}^1}\Omega^{\infty}(\tilde{\psi}^k)"] & {K[1/k]}
\end{tikzcd}
\]
where $\rho_K \colon K \longrightarrow K[1/k]$ is the canonical map.
\end{prop}

\begin{proof}
By \hyperref[1.9]{Corollary~\ref*{1.9}}, applied with $n=1$ and $\mathcal{F}=K[1/k]$, it suffices to check that the square commutes after restriction to $\mathrm{Sm}$, i.e.\ over the base $\mathrm{Spec}(\mathbb{Z})$ in \autocite{annala2025motivicspectrauniversalityktheory}. We first note that both operations $\psi^k$ and $\Omega^{\infty}_{\mathbb{P}^1}\Omega^{\infty}(\tilde{\psi}^k)$ are additive: the former by \hyperref[2.22]{Proposition~\ref*{2.22}(1)}, and the latter because it is the image of a map of spectra under $\Omega^{\infty}_{\mathbb{P}^1}\Omega^{\infty}$. Since $\rho_K$ is also additive, it follows that the composites $\rho_K \circ \psi^k$ and $\Omega^{\infty}_{\mathbb{P}^1}\Omega^{\infty}(\tilde{\psi}^k) \circ \rho_K$ are additive as well. Applying \autocite[Theorem~5.1.4]{annala2025motivicspectrauniversalityktheory} to $E=\Omega^{\infty}\mathrm{KGL}$ and $M=\Omega^{\infty}\mathrm{KGL}[1/k]$, we see that additive maps $K\longrightarrow \Omega^{\infty}_{\mathbb{P}^1}\Omega^{\infty}\mathrm{KGL}[1/k]\simeq K[1/k]$ are determined by their restrictions to $\mathrm{Pic}$, i.e., by elements of $\pi_0\mathrm{Map}(\mathrm{Pic},K[1/k])$. By \autocite[Proposition~4.3.2]{annala2025motivicspectrauniversalityktheory}, these are further determined by $\pi_0\mathrm{Map}(\mathbb{P}^{\infty},K[1/k])$. By the projective bundle formula, the transition maps $K_1(\mathbb{P}^{m+1})\longrightarrow K_1(\mathbb{P}^m)$ are surjective, hence so are the maps $K_1(\mathbb{P}^{m+1})[1/k]\longrightarrow K_1(\mathbb{P}^m)[1/k]$, and $(K_1(\mathbb{P}^m)[1/k])_{m\geq 0}$ is Mittag-Leffler. Therefore $\lim^1_m K_1(\mathbb{P}^m)[1/k]$ vanishes, and the Milnor sequence gives $\pi_0\mathrm{Map}(\mathbb{P}^{\infty},K[1/k])\cong \lim_m K_0(\mathbb{P}^m)[1/k]$. We are therefore reduced to checking that the two composites send $[\mathcal{O}(1)]$ to the same element of $K_0(\mathbb{P}^m)[1/k]$ for each $m$. Both images are equal to $[\mathcal{O}(k)]$, by \hyperref[2.22]{Proposition~\ref*{2.22}(5)} and by the construction of $\tilde{\psi}^k$ in \autocite[Example~9.6]{annala2024atiyahdualitymotivicspectra}, respectively.
\end{proof}

\begin{remark}\label{3.11}
Let $X \in \mathrm{dSch}^{\mathrm{qcqs}}$ and $n \in \mathbb{Z}$. The operations $\tilde{\psi}^k$ of \autocite[Example~9.6]{annala2024atiyahdualitymotivicspectra} induce Adams operations
\[
\pi_n\tilde{\psi}_X^k \colon K_n(X)[1/k] \longrightarrow K_n(X)[1/k].
\]
These operations are natural in $X$, together form a ring endomorphism of $K_*(X)[1/k]=\bigoplus_{n}K_n(X)[1/k]$, and satisfy $\pi_n\tilde{\psi}^k \circ \pi_n\tilde{\psi}^l = \pi_n\tilde{\psi}^{kl}$ on $K_n(X)[1/kl]$. Moreover, by \hyperref[3.10]{Proposition~\ref*{3.10}}, for $n \geq 0$, they agree with $\pi_n\psi^k[1/k]$, where $\psi^k$ are the Adams operations of \hyperref[2.21]{Definition~\ref*{2.21}}.
\end{remark}

\begin{corollary}\label{3.12}
Let $X$ be a qcqs derived scheme. Then there is a decomposition of grouplike $\mathbb{E}_\infty$-spaces
\[
K(X)_{\mathbb{Q}}\simeq\bigoplus_{i\in\mathbb{Z}}K^{(i)}(X)_{\mathbb{Q}},\qquad K^{(i)}(X)_{\mathbb{Q}}:=\mathrm{Map}_{\mathrm{MS}_X}(\mathbf{1}_X,\mathrm{KGL}^{(i)}_{\mathbb{Q}}),
\]
where $\mathbf{1}_X$ is the unit of $\mathrm{MS}_X$ and $\mathrm{KGL}_{\mathbb{Q}}\simeq\bigoplus_{i\in\mathbb{Z}}\mathrm{KGL}^{(i)}_{\mathbb{Q}}$ is the Adams decomposition of \autocite[Proposition~9.13]{annala2024atiyahdualitymotivicspectra}, such that for every $k\geq 1$ the map induced by $\tilde{\psi}^k\otimes\mathbb{Q}$ acts on $K^{(i)}(X)_{\mathbb{Q}}$ by multiplication by $k^i$. Moreover, for every $n\geq 0$, we have
\[
K_n(X)\otimes\mathbb{Q}\cong\bigoplus_{i\in\mathbb{Z}}K_n^{(i)}(X)_{\mathbb{Q}},
\]
where $K_n^{(i)}(X)_{\mathbb{Q}}:=\pi_nK^{(i)}(X)_{\mathbb{Q}}$ is the $k^i$-eigenspace of $\pi_n\psi^k_X\otimes\mathbb{Q}$ for any $k\geq 2$.
\end{corollary}
\begin{proof}
By \hyperref[3.9]{Remark~\ref*{3.9}}, we have $K(X)\simeq\mathrm{Map}_{\mathrm{MS}_X}(\mathbf{1}_X,\mathrm{KGL})$ as grouplike $\mathbb{E}_\infty$-spaces, and $\pi_n\mathrm{Map}_{\mathrm{MS}_X}(\mathbf{1}_X,E)\cong[\Sigma^n\mathbf{1}_X,E]$ for every $E\in\mathrm{MS}_X$ and $n\geq 0$, where $[A,B]:=\pi_0\mathrm{Map}_{\mathrm{MS}_X}(A,B)$. Since $\mathbf{1}_X$ is compact in $\mathrm{MS}_X$ \autocite[\S8, after Remark~8.7]{annala2024atiyahdualitymotivicspectra}, the functor $\mathrm{Map}_{\mathrm{MS}_X}(\mathbf{1}_X,-)$ commutes with filtered colimits. It also commutes with finite direct sums, since these are finite products in the stable $\infty$-category $\mathrm{MS}_X$. As every direct sum is the filtered colimit of its finite subsums, $\mathrm{Map}_{\mathrm{MS}_X}(\mathbf{1}_X,-)$ takes direct sums in $\mathrm{MS}_X$ to direct sums of grouplike $\mathbb{E}_\infty$-spaces. In particular, since $\mathrm{KGL}_{\mathbb{Q}}$ is the colimit of $\mathrm{KGL}\xrightarrow{\cdot 2}\mathrm{KGL}\xrightarrow{\cdot 3}\cdots$, we get $K(X)_{\mathbb{Q}}\simeq\mathrm{Map}_{\mathrm{MS}_X}(\mathbf{1}_X,\mathrm{KGL}_{\mathbb{Q}})$. Applying $\mathrm{Map}_{\mathrm{MS}_X}(\mathbf{1}_X,-)$ to the Adams decomposition $\mathrm{KGL}_{\mathbb{Q}}\simeq\bigoplus_{i\in\mathbb{Z}}\mathrm{KGL}^{(i)}_{\mathbb{Q}}$ of \autocite[Proposition~9.13(i)]{annala2024atiyahdualitymotivicspectra}, we obtain $K(X)_{\mathbb{Q}}\simeq\bigoplus_{i\in\mathbb{Z}}K^{(i)}(X)_{\mathbb{Q}}$ as grouplike $\mathbb{E}_\infty$-spaces. Since $\tilde{\psi}^k\otimes\mathbb{Q}\simeq k^i\cdot\mathrm{id}$ on $\mathrm{KGL}^{(i)}_{\mathbb{Q}}$ by \autocite[Proposition~9.13(iv)]{annala2024atiyahdualitymotivicspectra}, the induced map acts on $K^{(i)}(X)_{\mathbb{Q}}$ by multiplication by $k^i$.

For the last assertion, $\pi_n$ commutes with finite products and filtered colimits, hence with the direct sum above, so $K_n(X)\otimes\mathbb{Q}\cong\pi_n(K(X)_{\mathbb{Q}})\cong\bigoplus_{i\in\mathbb{Z}}K_n^{(i)}(X)_{\mathbb{Q}}$. Applying $\pi_n(-)\otimes\mathbb{Q}$ to the diagram of \hyperref[3.10]{Proposition~\ref*{3.10}} evaluated at $X$, the vertical maps become isomorphisms, since $\pi_n\rho_K$ is the localization map $K_n(X)\to K_n(X)[1/k]$ and $\mathbb{Z}[1/k]\otimes\mathbb{Q}\cong\mathbb{Q}$, and under $K_n(X)[1/k]\otimes\mathbb{Q}\cong[\Sigma^n\mathbf{1}_X,\mathrm{KGL}_{\mathbb{Q}}]$ the bottom map becomes composition with $\tilde{\psi}^k\otimes\mathbb{Q}$. Hence $\pi_n\psi^k_X\otimes\mathbb{Q}$ acts on $K_n^{(i)}(X)_{\mathbb{Q}}$ by multiplication by $k^i$. Since $k\geq 2$, the numbers $k^i$ for $i\in\mathbb{Z}$ are pairwise distinct, so $K_n^{(i)}(X)_{\mathbb{Q}}$ is exactly the $k^i$-eigenspace of $\pi_n\psi^k_X\otimes\mathbb{Q}$.
\end{proof}

\printbibliography[title=References]

\end{document}